\documentclass[11pt,reqno]{amsart}
\usepackage[T1]{fontenc}
\usepackage{lmodern,amsmath,amssymb,amsthm,microtype}
\usepackage[hmargin=1.05in,vmargin=1in]{geometry}
\usepackage[hidelinks]{hyperref}
\hypersetup{pdftitle={Minimality of the Simons cone and entire minimal graphs for the fractional perimeter}, pdfauthor={Manuel del Pino and Juncheng Wei}}
\newcommand{\E}{\mathbb E}
\newcommand{\PP}{\mathbb P}
\newcommand{\dd}{\,\mathrm d}
\newcommand{\sgn}{\operatorname{sgn}}
\newcommand{\R}{\mathbb R}
\newcommand{\PV}{\operatorname{PV}}
\newtheorem{theorem}{Theorem}[section]
\newtheorem{lemma}[theorem]{Lemma}
\numberwithin{equation}{section}
\title[Simons cone and entire fractional minimal graphs]{Minimality of the Simons cone and entire minimal graphs for the fractional perimeter}
\author[M. del Pino]{Manuel del Pino}
\address{Department of Mathematical Sciences, University of Bath, Bath BA2 7AY, United Kingdom}
\email{mdp59@bath.ac.uk}
\author[J. Wei]{Juncheng Wei}
\address{Department of Mathematics, The Chinese University of Hong Kong, Shatin, New Territories, Hong Kong}
\email{wei@math.cuhk.edu.hk}
\date{}
\begin{document}

\begin{abstract}
For every $0<s<1$ we prove that the Simons cone in $\mathbb R^8$
minimizes the fractional perimeter, and we construct an
entire minimal graph over $\mathbb R^8$ which is not a hyperplane. These are the fractional
analogues of the two classical results of Bombieri, De Giorgi and
Giusti. For the cone we obtain a quadratic lower bound for the
perimeter excess in terms of the volume of the symmetric difference.
The graph gives a counterexample to the fractional Bernstein
conjecture in ambient dimension nine. Its height vanishes precisely
on the Simons cone and changes sign under interchange of the two
$\mathbb R^4$ factors. Along directions bounded away from the cone,
the absolute value of the height grows like $r^{n_s}$, where
$2<n_s<3$ and $n_s\to3$ as $s\uparrow1$. The exponent is determined
by the radial Jacobi equation on the cone.
\end{abstract}

\maketitle

\section{Introduction}\label{introduction}

In their 1969 paper \emph{Minimal cones and the Bernstein problem},
Bombieri, De Giorgi and Giusti, Theorems A and B in \cite{BDG}, proved
that the Simons cone
\[
   \Sigma=\big\{(X,Y)\in\mathbb R^4\times\mathbb R^4:
                       |X|=|Y|\big\}
\]
is an area minimizing hypersurface in $\mathbb R^8$. More precisely,
the set
\[
   C=\big\{(X,Y)\in\mathbb R^4\times\mathbb R^4:|X|>|Y|\big\}
\]
minimizes the classical perimeter in every ball among sets with the
same exterior values. Here the perimeter is the seven-dimensional
area of the reduced boundary. Thus $\Sigma=\partial C$ minimizes
area even under perturbations that change the cone near its vertex.

In the same paper they constructed an entire minimal graph in
$\mathbb R^9$. It is the graph of a smooth nonaffine function
$U:\mathbb R^8\to\mathbb R$ satisfying
\[
   \operatorname{div}\left(
      \frac{\nabla U}{\sqrt{1+|\nabla U|^2}}
   \right)=0 \qquad\text{in }\mathbb R^8.
\]
The function depends only on $|X|$ and $|Y|$, satisfies
$U(Y,X)=-U(X,Y)$, and can be chosen positive in $C$. Its zero set
is therefore exactly the Simons cone. Bernstein \cite{Bernstein}
had proved that every entire minimal graph over $\mathbb R^2$ is
a plane. The higher dimensional extension was known to hold for
graphs over $\mathbb R^n$ up to $n=7$
\cite{DeGiorgi,Almgren,Simons}. The example of Bombieri, De Giorgi
and Giusti gave a counterexample in the first possible dimension,
with base $\mathbb R^8$ and ambient space $\mathbb R^9$.

In this paper we prove analogues of both results for the fractional
perimeter of Caffarelli, Roquejoffre and Savin \cite{CRS}, for every
$0<s<1$. The same cone minimizes the fractional perimeter and is
the zero set of an entire fractional minimal graph. One difference
already appears in the behavior of the graph at infinity. In the
classical example the height has cubic growth along each ray in
$C$. In the fractional problem the power depends on $s$ and has
to be determined as part of the construction.

\subsection*{Minimality of the Simons cone}

For a measurable set $E\subset\mathbb R^N$ and a bounded open set
$\Omega$, the fractional perimeter of $E$ in $\Omega$ is
\begin{equation}\label{perimeter}
   P_s(E;\Omega)
   =\frac12\iint_{(\mathbb R^N)^2\setminus(\Omega^c)^2}
      \frac{|\chi_E(x)-\chi_E(y)|}{|x-y|^{N+s}}\,dx\,dy .
\end{equation}
We say that $E$ is an entire minimizer if it minimizes
$P_s(\,\cdot\,;B)$ in every ball $B$ among sets that agree with
$E$ outside $B$. In the convention in which the kernel is written
$|x-y|^{-N-2\sigma}$, our range corresponds to $0<\sigma<1/2$.

The fractional mean curvature arises as the first variation of
\eqref{perimeter}. Formally, if $E_t$ is a smooth deformation of
$E$ supported in $\Omega$, with $E_0=E$ and outward normal
velocity $h$ at $t=0$, then
\[
   \left.\frac{d}{dt}P_s(E_t;\Omega)\right|_{t=0}
   =\int_{\partial E\cap\Omega}
      H_s^{(N)}[E](p)\,h(p)\,d\mathcal H^{N-1}(p),
\]
where, at a regular boundary point $p$,
\begin{equation}\label{outward}
   H_s^{(N)}[E](p)
   =\operatorname{PV}\int_{\mathbb R^N}
      \frac{\chi_{E^c}(y)-\chi_E(y)}{|p-y|^{N+s}}\,dy .
\end{equation}
Thus the equation for a stationary surface is $H_s^{(N)}[E]=0$
on the regular part of its boundary \cite{CRS,lawson}.

As we observed with D\'avila and the authors \cite{lawson} Section~1, after (1.3) ,
the Simons cone satisfies this equation for every $0<s<1$.
Indeed, by separate rotations in the two factors we may take any
point of $\Sigma\setminus\{0\}$ to $p=(ae_1,ae_1)$, with $a>0$.
Interchanging $X$ and $Y$ fixes $p$, preserves the kernel in
\eqref{outward}, and exchanges the two sides of $\Sigma$. The
integral over $\mathbb R^8\setminus B_\varepsilon(p)$ therefore
vanishes for every $\varepsilon>0$.

Our first theorem establishes the fractional analogue of the
minimizing property proved by Bombieri, De Giorgi and Giusti.
It compares $C$ with an arbitrary competitor $F$ and bounds the
increase in perimeter from below in terms of the volume on which
the two sets differ.

\begin{theorem}[Minimality of the Simons cone]\label{conemain}
There is a constant $c>0$ such that, for every $0<s<1$, every open
set $\Omega\subset B_R(0)\subset\mathbb R^8$, and every measurable
set $F$ equal to $C$ almost everywhere outside $\Omega$,
\[
   P_s(F;\Omega)-P_s(C;\Omega)
      \geq c\,R^{-8-s}|F\triangle C|^2 .
\]
In particular, $C$ is the unique minimizer for its exterior values,
up to sets of measure zero.
\end{theorem}

For $s$ sufficiently close to one, Novaga and Paolini (Theorems~1.1 and~1.2 in \cite{NP}), recently proved that $C$ minimizes
the fractional perimeter under compact perturbations. They used
the levels of
\[
   \Phi(X,Y)=|X|^4-|Y|^4
\]
to compare with the cone on either side. We use the same family.
The difficulty is to estimate the curvature of a nonzero level far
from the origin, where the level approaches $\Sigma$. The curvature
at such a point depends on the whole sublevel set, and the quantity
whose sign we need tends to zero. We obtain a quantitative bound
valid up to the cone for every $0<s<1$. The nonlocal calibration
of Cabr\'e \cite{Cab} then gives the perimeter estimate in
Theorem~\ref{conemain}.

\subsection*{An entire minimal graph over $\mathbb R^8$}

By an entire fractional minimal graph over $\mathbb R^n$ we mean
the graph of a function $u:\mathbb R^n\to\mathbb R$ whose subgraph
\[
   E_u=\{(x,z)\in\mathbb R^n\times\mathbb R:z<u(x)\}
\]
minimizes the fractional perimeter in every ball in
$\mathbb R^{n+1}$.

The fractional Bernstein problem asks in which dimensions every entire minimizing graph is a hyperplane. In our recent work
\cite{DPWnear} we constructed non-planar entire graphs over
$\mathbb R^8$ with zero fractional mean curvature for any $s$
sufficiently close to one. The construction matches a classical
Bombieri--De Giorgi--Giusti graph in the inner region with a family
of fractional minimal hypersurfaces asymptotic to the Simons cone
at infinity. After normalization, the graphs converge locally to
the classical graph as $s\uparrow1$.

Here we use upper and lower barriers to construct a non-planar
entire minimizing graph over $\mathbb R^8$ for every $0<s<1$.
To describe its growth we write
\[
   x=(X,Y),\qquad r=|x|,\qquad
   q=\frac{|X|^2-|Y|^2}{r^2}\quad (r>0).
\]
Thus $q=0$ on $\Sigma$ and $0<q\leq1$ in $C$.

\begin{theorem}[A counterexample to the fractional Bernstein conjecture
over $\mathbb R^8$]\label{graphmain}
For every $0<s<1$ there is a smooth nonaffine function
$u_s:\mathbb R^8\to\mathbb R$ whose subgraph $E_{u_s}$ minimizes
$P_s$ in every ball in $\mathbb R^9$. The function $u_s$ is
invariant under $O(4)\times O(4)$, satisfies
$u_s(Y,X)=-u_s(X,Y)$, and is strictly positive in $C$.
In particular,
\[
   \{x\in\mathbb R^8:u_s(x)=0\}=\Sigma .
\]
There are an exponent $2<n_s<3$ and constants $c_s,C_s,M_s>0$
such that, for all sufficiently large $r$,
\begin{equation}\label{solutionheight}
   c_s r^{n_s}q-M_s\leq u_s(x)\leq C_s r^{n_s}q,
   \qquad 0<q\leq1 .
\end{equation}
Moreover, $n_s\to3$ as $s\uparrow1$, and
\[
   \chi_{R^{-1}E_{u_s}}\longrightarrow\chi_{C\times\mathbb R}
   \qquad\text{in }L^1_{\mathrm{loc}}(\mathbb R^9)
   \quad\text{as }R\to\infty .
\]
\end{theorem}

Eight is the smallest base dimension in which a nonaffine entire
minimizing graph can exist for every $0<s<1$. Indeed, when $s$ is
sufficiently close to one, all minimizing cones in $\mathbb R^n$
are flat for $n\leq7$ \cite{CV11,CV2013}. By the theorem of Figalli
and Valdinoci, Theorem~1.2 in \cite{FV2017}, every entire minimizing
graph over $\mathbb R^n$ is then a hyperplane. In base dimension
eight the Simons cone has a further property used in our
construction. Among Lawson cones in $\mathbb R^m\times\mathbb R^n$
with $m+n=8$, the type $(4,4)$ is the only one for which the two
factors can be interchanged to reverse the sign of the height.

For a fixed small $s$, dimension seven presents a different
possibility. Suppose that a sequence of dilations of a minimizing
subgraph converges to $D\times\mathbb R$, where $D$ is one side
of a stationary Lawson cone. The cylinder minimizes the fractional
perimeter, and hence so does $D$ by dimension reduction \cite{CRS}.
In particular, $\partial D$ must be stable. In our work with
D\'avila, Theorems~3 and~4 in \cite{lawson} we found that the three
Lawson types $(4,3)$, $(5,2)$ and $(6,1)$ in $\mathbb R^7$ are
stable for sufficiently small $s$. Their stability intervals are
determined in \cite{DGQWZ}. Each type is stable precisely for
$0<s\leq\sigma_{m,n}$. For the type $(4,3)$, Palatucci \cite{Pa}
proved minimality for sufficiently small $s$, and Gui, Qian, the second author and Zhao \cite{Zhao} have obtained a construction of entire graphs over $\mathbb R^7$ in the
stable range $0<s<\sigma_{4,3}$, with $\sigma_{4,3}\simeq0.233033$. Above this
threshold, instability rules out the $(4,3)$ cone as the base of
such a cylindrical limit.

\subsection*{The growth of the graph}

To see how the cone determines the growth exponent, write
\[
   |X|=r\cos\theta,\qquad |Y|=r\sin\theta .
\]
The cone corresponds to $\theta=\pi/4$. The classical graph is
described at infinity by a height $r^3g(\theta)$, where $g$ has
a simple zero at $\pi/4$. See (2.6) and Theorem~3 in \cite{DKW}.
Consider more generally a height $r^d g(\theta)$ with the same
simple zero. On a fixed nonzero level the angular distance to
$\pi/4$ is of order $r^{-d}$. The normal displacement of the level
from $\Sigma$ is therefore of order $r^{1-d}$. It is this
displacement that enters the linearized curvature equation on
the cone.

With D\'avila we derived the fractional Jacobi operator by computing
the first variation of the fractional mean curvature under normal
perturbations, (1.5) and Proposition~B.1 in  \cite{lawson}.
On the Simons cone the radial Jacobi equation has two decaying
solutions of the form $r^{-m}$. We show in
Section~\ref{sec:gamma-indicial} that the smaller exponent $m_s$
lies strictly between one and two and tends to two as $s\uparrow1$.
Matching the displacement $r^{1-d}$ with $r^{-m_s}$ gives
\[
   n_s=1+m_s .
\]
For the graph in Theorem~\ref{graphmain}, the bounds
\eqref{solutionheight} show that a fixed nonzero horizontal section
approaches $\Sigma$ at distance comparable to $r^{1-n_s}$.
Whether the rescaled heights $R^{-n_s}u_s(Rx)$ converge to a single
angular profile remains open for these graphs.

A related effect of the nonlocal curvature appears in our
construction with D\'avila of the fractional catenoid,
Theorems~1 and~2 in \cite{lawson}. The classical catenoid has
logarithmic growth. For $s$ close to one, the curvature equation
on the upper sheet of the fractional catenoid contains a
contribution from the lower sheet. Although small on bounded
sets, this term enters the leading equation at infinity and gives
rise to a conical end. In the present problem symmetry fixes the
cone for every $s$. The nonlocal interaction changes the rate at
which the horizontal sections approach it.

We construct the graph by solving Dirichlet problems on expanding
balls between an upper and a lower barrier. The main difficulty
arises at large radius near the Simons cone. There we compare the
graph of a barrier with the vertical cylinder over its horizontal
section. The curvature of the cylinder tends to zero as the section
approaches the cone, so the error in this comparison must be small
enough to preserve the sign of the curvature. In
Section~\ref{sec:outline} we explain how we obtain this estimate
and how the two barriers give the growth bound
\eqref{solutionheight}.

\section{Outline of the proofs}\label{sec:outline}
The two proofs use the same estimate for the curvature of the quartic
levels $|X|^4-|Y|^4=t$. We first explain how this estimate gives
minimality of the cone. For the graph it gives the sign needed for
the lower barrier. The upper barrier requires a different choice of levels.

\subsection{Comparing with the cone}
At a smooth point $x\in\partial E$ we use the outward curvature
\begin{equation}\label{outward}
 H_s^{(N)}[E](x)=\PV\int_{\mathbb R^N}
       \frac{\chi_{E^c}(y)-\chi_E(y)}{|x-y|^{N+s}}\,dy .
\end{equation}
Novaga and Paolini \cite{NP} used the levels of
$\Phi(X,Y)=|X|^4-|Y|^4=r^4q$ to compare with the cone. We use the
same levels. The estimate that gives both theorems is a lower bound,
proportional to $r^{-s}|q|$, for their absolute curvature, with
opposite signs on the two sides of $\Sigma$. To see why this is the
right estimate, let $F$ be a competitor. On $C\setminus F$ the quartic
level through $x$ has positive sublevel curvature. On $F\setminus C$
it has negative sublevel curvature. In the calibration inequality the
two regions therefore contribute with the same sign, and
\[
 P_s(F;\Omega)-P_s(C;\Omega)
       \ge c\int_{F\triangle C}|x|^{-s}|q(x)|\,dx .
\]
The weight vanishes along $\Sigma$ to first order. In $B_R$ the region where the weight is below $a$ has volume
at most a constant times $aR^{8+s}$. Integrating in $a$ gives the
square of $|F\triangle C|$ in Theorem~\ref{conemain}. The comparison
also permits changes at the vertex, since $|x|^{-s}$ is locally
integrable in $\mathbb R^8$.

We prove the curvature bound for $0<q\le1/2$ in
Appendix~\ref{nearq} by integrating signed volumes of balls.
For $1/2\le q\le1$ we prove it in Appendix~\ref{farq} using
Gaussian kernels. In Section~\ref{sec:cone-cal} we apply these bounds
in Cabr\'e's nonlocal calibration \cite{Cab} and deduce the perimeter
estimate of Theorem~\ref{conemain}. For the classical calibration and the foliation
by minimal hypersurfaces see \cite{DeP,HS}.

\subsection{The two barriers for the graph}
For the graph we follow the comparison argument of Bombieri, De Giorgi
and Giusti,  pp.~260--261, (15)--(22) in  \cite{BDG}. With
$Q=|X|^2-|Y|^2=r^2q$, their lower barrier has height $r^3q$ in $C$.
The upper barrier contains an angular correction of the same degree,
\begin{equation}\label{old}
 F_1=r^3q,\qquad F_2=H\big(r^2q+r^3(q+Aq^\lambda)\big),
 \qquad \frac{21}{16}<\lambda<\frac43 .
\end{equation}
On the positive axis $H(0)=0$ and, for a suitable $B>0$,
\[
 H'(z)=\exp\left(\frac{B}{\lambda-1}
          \int_{z^{\lambda-1}}^\infty\frac{dw}{1+w^3}\right).
\]
The concavity of $H$ controls the terms in the graph equation that
disappear in the equation for its levels. For the more precise classical profile
$r^3g(\theta)$ see  (2.6) and Theorem~3 in \cite{DKW}, and for the
geometry at infinity of entire minimal graphs see \cite{Simon89}.
A related uniqueness result for the cylindrical tangent cone at a
singular point of a classical minimizer is due to Sz\'ekelyhidi
\cite{Szekelyhidi}.

There are two regimes at large $r$. At a fixed positive angle the slope
is large, and the graph is well approximated locally by the vertical
cylinder over its horizontal section. As the angle tends to the cone,
both curvatures vanish. An absolute bound for their difference then
loses the sign. We estimate that difference to first order in $q$.
A distinction between two regions at large radius also occurs in the
translator construction, Sections~3--4 and~6 in  \cite{translator}, where
the transition is described by a parabolic equation along the end.

For a height $F$ write $E_F=\{(x,z):z<F(x)\}$. Integrating
\eqref{outward} in the vertical variable gives the graph curvature
\begin{equation}\label{op-graph}
 \mathcal H_s[F](x)=H_s^{(9)}[E_F](x,F(x))
 =2\PV\int_{\mathbb R^8}
 \frac{1}{|x-y|^{8+s}}\int_0^{(F(x)-F(y))/|x-y|}
 \frac{d\tau}{(1+\tau^2)^{(9+s)/2}}\,dy .
\end{equation}
The quadratic $Q$ and the quartic $\Phi$ supply the two signs we need.
The positive superlevels of $Q$ have positive outward curvature, so we
start the upper barrier at degree two. We would like it to have degree
$n_s$ at infinity. In Section~\ref{sec:gamma-indicial} we determine
$n_s$ from the radial Jacobi equation on $\Sigma$. At this degree
the linear term in $q$ vanishes because $r^{1-n_s}$ is a Jacobi field.
In Section~\ref{sec:angular-upper} we correct the angular dependence
of the height to obtain positive level curvature at degree $n_s$.
For a degree $d$ just below $n_s$ we also obtain a positive term of
order $(n_s-d)q$, since the Jacobi coefficient has a simple zero.
In Section~\ref{uppersmooth} we let $d$ tend slowly to $n_s$ with the
radius. This term then controls the error in replacing the graph by
its cylinder and gives the global upper barrier.

For the lower barrier we approach $n_s$ from above. Here the positive
superlevels of $\Phi$ have the required negative curvature by the cone
estimate. We prescribe the inverse angular function so that the equation
for a level involves a convex combination of $\rho^{-d}$ and
$\rho^{-4}$, where $\rho$ is the radius after dilation. The first power
sets the growth of the height. The second retains the sign of the
quartic levels up to the axis. In Section~\ref{sec:lower} we carry
out this construction and truncate the height near the origin. The
resulting lower barrier lies below the upper one throughout $C$ and
has the same order of growth on each closed sector inside $C$.

\subsection{Comparison on expanding balls}
In Section~\ref{exhaustion} we prove Theorem~\ref{graphmain} by
prescribing the upper barrier outside each ball and solving the graph
equation inside.
An inequality on $C$ reverses when $X$ and $Y$ are interchanged. We
therefore average the kernel over rotations in the two factors and
prove comparison on $C$. The resulting
upper and lower bounds hold on every fixed ball independently of the
outer radius. The Dirichlet theorem of Cozzi and Lombardini
\cite{CLgraph} and the interior gradient estimate of Cabr\'e and Cozzi
\cite{CCgraph} then give an entire minimizing graph by passage to the
limit. The lower barrier stays positive somewhere in $C$. This excludes
the zero solution, the only affine function with the required symmetries.
At the end of Section~\ref{exhaustion} we use the growth bounds to
identify the limit of the dilated subgraphs as $C\times\mathbb R$.
For
regularity and maximum principles for nonlocal surfaces see
\cite{BFV,DSV2025}, and for nonlocal Schauder estimates see \cite{JX}.
The classical Dirichlet theory is due to Jenkins and Serrin \cite{JS}.
Constructions from a minimizer in one lower dimension also occur in
the Allen--Cahn and free boundary problems \cite{JM,LWWAC,LWW}.

\section{Minimality of the Simons cone}\label{sec:cone-cal}
We prove Theorem~\ref{conemain} by comparing an arbitrary competitor
with the cone. The curvature of the quartic level through each point
gives a lower bound for the perimeter cost of changing sides there.

Set $\Phi(X,Y)=|X|^4-|Y|^4=r^4q$ and $C=\{\Phi>0\}$. On each side of the cone the nonzero levels are dilations of a single hypersurface.
At $x\ne0$ let
\[
 h_s(x)=H_s^{(8)}[\{\Phi<\Phi(x)\}](x).
\]

\begin{lemma}\label{quartic-both}
For every $0<s<1$ and $q(x)\ne0$,
\begin{equation}\label{quartic-both-eq}
 \operatorname{sgn}(q(x))\,h_s(x)
       \ge \frac{|S^7|}{200}\,|x|^{-s}|q(x)|.
\end{equation}
\end{lemma}
\begin{proof}
By homogeneity and the symmetry $h_s(Y,X)=-h_s(X,Y)$, it suffices to consider points on the unit sphere with $q(x)=t>0$. Fix a unit vector $e\in\mathbb R^4$ and put
\begin{equation}\label{unitlevel}
 x_t=\big(\sqrt{(1+t)/2}\,e,\sqrt{(1-t)/2}\,e\big),\qquad
 K_s(t)=H_s^{(8)}[\{\Phi<t\}](x_t).
\end{equation}
Thus $|x_t|=1$ and $q(x_t)=t$. For $0<t\le1/2$ the signed volume estimate in
Appendix~\ref{nearq} gives $K_s(t)\ge |S^7|t/200$.

For $1/2\le t\le1$ we use the Gaussian representation of
Appendix~\ref{farq}. Let $p(\rho,t)$ be the probability that
$\Phi(y)>4t$ under the density $(\rho/\pi)^4e^{-\rho|y-\sqrt2x_t|^2}$.
The outward curvature of the sublevel $\{\Phi<4t\}$ at $\sqrt2x_t$ is
\[
 \frac{2\pi^4}{\Gamma(4+s/2)}
 \int_0^\infty \rho^{s/2-1}\big(p(\rho,t)-\tfrac12\big)\,d\rho .
\]
The integrand is nonnegative for all $\rho\geq 0$. On $1\le\rho\le5$,
\eqref{directprob} gives $p(\rho,t)\ge13/25$. Since
$\Gamma(4+s/2)\le24$ by log convexity between $4$ and $5$, the
integral with its prefactor is at least $\pi^4\log(5)/600$.
Rescaling to unit radius multiplies this bound by $2^{s/2}$.
Since $|S^7|=\pi^4/3$, this proves the estimate also in this range.
\end{proof}

\begin{proof}[Proof of Theorem~\ref{conemain}]
Let $F$ agree with $C$ outside $\Omega$. Following Cabr\'e \cite{Cab},
we order the quartic levels by
\[
 \zeta(x,y)=\operatorname{sgn}\big(\Phi(x)-\Phi(y)\big).
\]
For $v=\chi_F$ one has
$|v(x)-v(y)|\ge\zeta(x,y)(v(x)-v(y))$, with equality for $v=\chi_C$.
Let $P_{s,\varepsilon}$ denote the relative perimeter with
$|x-y|>\varepsilon$, and put
\[
 D_\varepsilon(x)=\int_{|y-x|>\varepsilon}
       \frac{\zeta(x,y)}{|x-y|^{8+s}}\,dy .
\]
Subtracting the equality for $C$ from the inequality for $F$ and
using antisymmetry gives
\[
 P_{s,\varepsilon}(F;\Omega)-P_{s,\varepsilon}(C;\Omega)
     \ge \int_\Omega(\chi_F-\chi_C)D_\varepsilon\,dx .
\]
For each $x\ne0$,
$D_\varepsilon(x)\to-h_s(x)$ with our convention for the outward
curvature. Moreover $|D_\varepsilon(x)|\le C_s|x|^{-s}$
uniformly in $\varepsilon$. At unit radius the levels admit tangent
graph representations with a uniform quadratic bound, since
$|\nabla\Phi|$ has a positive minimum on $S^7$. Subtracting the tangent
halfspace in a fixed neighborhood bounds the local integral by
 $C\int_0^1 t^{-s}\,dt$. The rest is bounded by integrability of the
kernel at infinity. Scaling gives the asserted majorant, which is
integrable across the vertex.

The cone has finite relative $s$-perimeter on bounded sets. This follows,
for example, by cutting it off on a larger ball and using the $L^1$
translation bound for a set of finite classical perimeter near the
diagonal. We may assume $P_s(F;\Omega)<\infty$. Monotone convergence
for each perimeter and dominated convergence on the right now give
\begin{equation}\label{cone-inner-comparison}
 P_s(F;\Omega)-P_s(C;\Omega)
 \ge\int_{F\triangle C}|h_s(x)|\,dx
 \ge\frac{|S^7|}{200}\int_{F\triangle C}|x|^{-s}|q(x)|\,dx .
\end{equation}
Indeed, in $C\setminus F$ the two factors $\chi_F-\chi_C$ and $-h_s$
are both negative, and in $F\setminus C$ they are both positive.

To obtain the stated bound, take $\Omega\subset B_R$,
write $m=|F\triangle C|$, and let $w(x)=|x|^{-s}|q(x)|$. Under
uniform probability measure on $S^7$ the coordinate $q$ has density
$3(1-q^2)/4$ on $[-1,1]$. This follows since $(1+q)/2=|X|^2$ on
the unit sphere has the beta law with parameters $(2,2)$.
Polar integration gives, for every $a>0$,
\[
 |\{x\in B_R:w(x)<a\}|
 \le \frac{3|S^7|}{2}\,a\int_0^R r^{7+s}\,dr
 =A_R a,\qquad A_R=\frac{3|S^7|R^{8+s}}{2(8+s)} .
\]
Thus $\int_{F\triangle C}w\,dx\ge\int_0^{m/A_R}(m-A_Ra)\,da
=m^2/(2A_R)$. In particular \eqref{cone-inner-comparison} yields
\begin{equation}\label{quant-cone-excess}
 P_s(F;\Omega)-P_s(C;\Omega)\ge
 \frac{8+s}{600}\,\frac{|F\triangle C|^2}{R^{8+s}} .
\end{equation}
\end{proof}
\subsection*{A consequence for the second variation}
We also obtain a lower bound for the second variation on $\Sigma$. For $h\in C_c^\infty(\Sigma\setminus\{0\})$ take the
normal graph of $\varepsilon h$, bounding a perturbation $C_\varepsilon$
of $C$. At $P\in\Sigma$, with $r=|P|$ and $x=P+t\nu(P)$, where $\nu$ is the outward unit normal to $C$, one has
\[
 |x|^2=r^2+t^2,\qquad |q(x)|=\frac{2r|t|}{r^2+t^2}.
\]
Since the normal coordinate Jacobian is $1+O(|t|)$ on the support,
integration between $0$ and $\varepsilon h(P)$ gives
\[
 \int_{C_\varepsilon\triangle C}|x|^{-s}|q(x)|\,dx
 =\varepsilon^2\int_\Sigma |P|^{-1-s}h(P)^2\,d\mathcal H^7(P)
       +o(\varepsilon^2).
\]
The support of the variation stays a positive distance from the vertex.
Its interaction with a ball about the vertex has a smooth kernel, so the
second variation formula of  [Proposition~B.2 in \cite{lawson} applies.
Since the first variation vanishes, \eqref{cone-inner-comparison} gives
\begin{equation}\label{cone-second}
 \delta^2 P_s(C)[h]\ge \frac{|S^7|}{100}
           \int_\Sigma |P|^{-1-s}h(P)^2\,d\mathcal H^7(P).
\end{equation}

\section{The radial Jacobi exponents of the Simons cone}\label{sec:gamma-indicial}
We determine the two powers of the radius that solve the Jacobi
equation on $\Sigma$. The more slowly decaying solution determines
the exponent $n_s$ in the height estimate~\eqref{solutionheight}.

Write $\nu$ for the outward unit normal to $C$. With the convention
\eqref{outward}, the derivative of the curvature under a normal
displacement $h\nu$ is $-2\mathcal J_\Sigma h$, where
\[
 \mathcal J_\Sigma h(P)=\PV\int_\Sigma
 \frac{h(y)-h(P)\nu(P)\cdot\nu(y)}{|P-y|^{8+s}}\,d\mathcal H^7(y)
 \qquad(P\in\Sigma\setminus\{0\}).
\]
This is the operator we derived with D\'avila in our work on Lawson
cones, (1.4) and Section~4 in\cite{DDWcones}. In the published
formulation, (1.5) and Proposition~B.1 in \cite{lawson} the curvature
has the opposite sign. The numerator can be written as
\[
  h(y)-h(P)+h(P)\big(1-\nu(P)\cdot\nu(y)\big).
\]
The first difference measures the variation of $h$ along the surface.
The second term is present even for a constant normal displacement,
because the normal varies along the cone. In the classical limit these
terms give, up to the same factor, $\Delta_\Sigma h$ and
$|A_\Sigma|^2h$, respectively,  (1.6) in \cite{lawson}.

To find the decay of a section of fixed height we apply this formula
to $h(y)=|y|^{-m}$. The cone is invariant under dilations and the
rotation group is transitive on its link. Thus evaluating the operator
at one point of unit radius suffices. At radius $r$ the result is
$r^{-m-1-s}$ times that value. The radial field solves the linearized
equation precisely when the coefficient vanishes.

Let $\Lambda=\Sigma\cap S^7$ be the link of the cone. Fix $e\in S^3$
and $P=(e,e)/\sqrt2$. Write a point on $\Sigma$ as
$y=\rho(\xi,\zeta)/\sqrt2$. With normalized surface measure on
$\Lambda$, the directions $\xi,\zeta$ are independent and uniform
on $S^3$. For a function $f$ on $S^3$ denote expectation by $\mathbb E f= \frac{1}{2\pi^2} \int_{S^3} f(x) d \sigma$. Set $T=(\xi\cdot e+\zeta\cdot e)/2$. Then
$|P-y|^2=1+\rho^2-2\rho T$ and $\nu(P)\cdot\nu(y)=T$.
Let $k=4+s/2$. Evaluating $\mathcal J_\Sigma$ on the radial field
$|y|^{-m}$ at $P$ and dividing by the area $|\Lambda|$ gives
\begin{equation}\label{eq:jacobi-radial}
 J_s(m)=\operatorname{PV}\int_0^\infty \rho^6\,
 \mathbb E\frac{\rho^{-m}-T}{(1+\rho^2-2\rho T)^k}\,d\rho .
\end{equation}
The two terms of the Jacobi operator contribute
$\rho^{-m}-1$ and $1-T$, respectively. The integral converges at
zero and at infinity for $-1-s<m<7$.

We express $J_s$ as a convergent series of gamma functions. Setting $a=(7-m)/2$, define
\[
 b_j=\frac{(5/2)_j\,\Gamma(j+4)\Gamma(j+1+s/2)}
               {4(3)_j(4)_j j!},
 \qquad
 R_j(m)=
 \frac{\Gamma(j+a)\Gamma(j+k-a)}
 {(j+3/2)\Gamma(j+2)\Gamma(j+1+s/2)} ,
\]
where $(b)_j=\Gamma(b+j)/\Gamma(b)$ is the Pochhammer symbol. We claim that
\begin{equation}\label{eq:gamma-jacobi}
         J_s(m)=\frac{1}{2\Gamma(k)}
                \sum_{j=0}^\infty b_j\big(R_j(m)-1\big).
\end{equation}
All the weights $b_j$ are positive. This feature of the expansion will
let us determine the sign of $J_s$ by comparing pairs of gamma factors.
The same formula holds at $s=0$. Replacing $m$ by $6-s-m$ interchanges
$a$ and $k-a$, so $J_s(m)=J_s(6-s-m)$.

To prove \eqref{eq:gamma-jacobi}, observe that $(\xi+\zeta)/2$ is
rotation invariant in $\mathbb R^4$. Its squared length
$(1+\xi\cdot\zeta)/2$ has a beta distribution with parameters
$(3/2,3/2)$. Its direction is independent of the length and uniform
on $S^3$. The square of its first coordinate has a beta distribution
with parameters $(1/2,3/2)$, so
\[
      \mathbb E T^{2j}=\frac{(1/2)_j(3/2)_j}{(2)_j(3)_j},
      \qquad \mathbb E T^{2j+1}=0 .
\]
For $0<h<1$, replace $2\rho T$ by $2h\rho T$ in the denominator of
\eqref{eq:jacobi-radial}. Expand the kernel in powers of
$2h\rho T/(1+\rho^2)$, take expectations and use the identity
\[
 \int_0^\infty\frac{\rho^{b-1}}{(1+\rho^2)^d}\,d\rho
    =\frac{\Gamma(b/2)\Gamma(d-b/2)}{2\Gamma(d)} .
\]
For fixed $h<1$ the two series converge separately. After
multiplication by $2\Gamma(k)$, their terms are
\[
 h^{2j}\frac{(3/2)_j\,\Gamma(j+a)\Gamma(j+k-a)}{(2)_j(3)_j j!}
       =h^{2j} b_j R_j(m),
 \qquad h^{2j+1}b_j .
\]
By Stirling's formula, $b_j=O((1+j)^{(s-1)/2})$ and
$R_j(m)=1+O((1+j)^{-1})$ locally uniformly for $-1-s<m<7$.
Thus the series in \eqref{eq:gamma-jacobi} converges absolutely for
$s<1$ and $(1-h)\sum_{j\ge0}h^{2j}b_j\to0$ as $h\uparrow1$.
To pass to the limit in the integral, change $\rho$ to $1/\rho$ on
$(1,\infty)$. The combined numerator on $(0,1)$ is
\[
 \rho^{6-m}+\rho^{s+m}-(\rho^6+\rho^s)T
       =O\big((1-\rho)^2+1-T\big)\qquad(\rho\to1),
\]
which is integrable against the kernel near $P$ for $s<1$. For $T\ge0$
the original kernel dominates the regularized one. For $T<0$ the
denominator is bounded away from zero. Dominated convergence now applies.
Inversion changes the radius of the excluded ball $B_\varepsilon(P)$
by $O(\varepsilon^2)$. The resulting error is $O(\varepsilon^{1-s})$,
so the limit agrees with the principal value in \eqref{eq:jacobi-radial}.

To locate the roots, note that $R_j(1)=(j+2)/(j+3/2)>1$, while
\[
 R_j(2)=\frac{\Gamma(j+3/2)\Gamma(j+3/2+s/2)}
                    {\Gamma(j+2)\Gamma(j+1+s/2)}<1,
\]
by strict log convexity of $\Gamma$. Indeed, the numerator arguments
lie strictly between the denominator arguments and have the same sum.
For $m<(6-s)/2$ the larger numerator argument is $j+a$. As $m$
increases the two arguments approach each other, so $R_j(m)$ strictly
decreases. Thus $J_s(1)>0>J_s(2)$. The smaller zero $m_s$ lies in
$(1,2)$, and the other zero is $6-s-m_s$.

We will also need the amount by which the curvature changes when the
degree moves off the smaller root. The reciprocal-radius formula above
gives directly
\[
 J_s'(m)=\int_0^1 (\rho^{s+m}-\rho^{6-m})\log\rho\,
       \mathbb E(1+\rho^2-2\rho T)^{-k}\,d\rho .
\]
The two factors preceding the angular average vanish to first order
at $\rho=1$, so differentiation is justified by the same local
integrable bound as before. For $m<(6-s)/2$ the integrand is strictly
negative. In particular the root is simple. A height of degree $d$
has normal displacement of degree $1-d$ on a fixed level. We therefore
take $n_s=1+m_s$, and use the opposite signs of $J_s(d-1)$ on either
side of $d=n_s$ to construct the two barriers.

We next compute the limit as $s\uparrow1$. Uniformly for $1\le m\le2$,
\[
 (1-s)J_s(m)\longrightarrow
 \frac{|S^6|}{14|\Lambda|}\,(m-2)(m-3).
\]
To see this, write $w(y)=|y|^{-m}$ and use geodesic coordinates on
$\Sigma$ about $P$. The linear term of $w(y)-\nu(P)\cdot\nu(y)$ has
zero average on tangent spheres. The trace of the quadratic term is
$(\Delta_\Sigma w+|A_\Sigma|^2)/2$ at $P$, since $|\nu|=1$.
The volume density and the ratio $|y-P|/|z|$ both equal
$1+O(|z|^2)$ in these coordinates. The cubic remainder and the
integral away from $P$ stay bounded uniformly in $m$ and $s$ near
one. The angular factor is $|S^6|/7$, and
$(1-s)\int_0^1 h^{-s}\,dh=1$. At $P$ we have
$|A_\Sigma|^2=6$ and $\Delta_\Sigma w=m(m-5)$.
The only root of the limiting polynomial in $[1,2]$ is $2$.
Hence $m_s\to2$ and $n_s\to3$.

\subsection{The equation for a homogeneous height}
For $x=(X,Y)\ne0$ set $\theta(x)=\arccos(|X|/|x|)$, so that
$q(x)=\cos(2\theta(x))$. Let $F(x)=r^d g(\theta(x))$ be odd under the exchange of the factors,
and suppose its regular levels have zero fractional mean curvature. For
$\omega_\theta=(\cos\theta\,e,\sin\theta\,e)$, its angular equation is
\begin{equation}\label{angular-exact}
 \PV\int_{S^7}\int_0^\infty
 \frac{\sgn\!\left(\rho^d g(\theta(\omega))-g(\theta)\right)}
      {|\rho\omega-\omega_\theta|^{8+s}}\,\rho^7\,d\rho\,d\omega=0 .
\end{equation}
Indeed this is \eqref{outward} for the sublevel $\{F<g(\theta)\}$ at
$\omega_\theta$, in polar coordinates $y=\rho\omega$. The principal value
removes $|\rho\omega-\omega_\theta|\le\delta$ before integration.
Oddness gives $g(\pi/4)=0$. Smoothness on the axis gives $g'(0)=0$.
In the classical case $d=3$, the equation for the levels is
$\operatorname{div}(\nabla F/|\nabla F|)=0$. It becomes
\[
 \left(\frac{\sin^3(2\theta)g'}{\sqrt{9g^2+(g')^2}}\right)'
 +\frac{21\sin^3(2\theta)g}{\sqrt{9g^2+(g')^2}}=0
 \qquad(0<\theta<\pi/4)
\]
as in  (2.6) \cite{DKW}, after interchanging the factors.
Equation \eqref{angular-exact} describes the limiting profile in the
near-one construction of \cite{DPWnear}. For Theorem~\ref{graphmain}
we construct two functions whose levels have curvatures of opposite signs.

\subsection{The height exponent at order zero}\label{subsec:watson}
The series \eqref{eq:gamma-jacobi} can be summed explicitly at $s=0$.
For $1<m\le2$, let
\[
 x=\frac{3-m}{4},\qquad
 Y(x)=\frac{\Gamma(1/2+x)\Gamma(1-x)}
            {\Gamma(1+x)\Gamma(1/2-x)} .
\]
Then
\begin{equation}\label{eq:closed-s0}
  J_0(m)=\frac{1}{12}
  \left[6-8\left\{\left(\tfrac12+x\right)Y(x)
            +\left(\tfrac12-x\right)Y(x)^{-1}\right\}\right].
\end{equation}
Writing $J_0(m_0)=0$ for the smaller root, we obtain
\[
        1+m_s\ \longrightarrow\ 1+m_0\simeq 2.5273
                   \qquad (s\downarrow0).
\]
Continuity of the root follows from uniform convergence of the gamma
series for $m\in[1,2]$ and $s$ in a compact subset of $[0,1)$, together
with strict monotonicity.

To prove \eqref{eq:closed-s0}, set $a=2+2x$, $b=2-2x$ and write
\[
 T(c)=\sum_{j=0}^\infty
 \frac{(c)_j}{(2)_j(2c)_j j!}
 \big\{\Gamma(j+a)\Gamma(j+b)
       -(j+3/2)\Gamma(j+2)\Gamma(j+1)\big\}.
\]
By the ratio estimate in the proof of \eqref{eq:gamma-jacobi},
this series converges locally uniformly for $\mathop{\rm Re}c>1$.
At $c=3/2$ it equals $12J_0(m)$. For real $c>2$ the two parts also
converge separately. The second sum is
\[
 \sum_{j=0}^\infty(j+3/2)\frac{(c)_j}{(2c)_j}
   =\frac{c(2c-1)}{(c-1)(c-2)}+\frac{3(2c-1)}{2(c-1)},
\]
by Gauss's formula for the hypergeometric function and its first
derivative at unity. Its continuation equals $-6$ at $c=3/2$.
The first sum is $\Gamma(a)\Gamma(b)\,{}_3F_2(a,b,c;2,2c;1)$.
Coefficientwise,
\[
 {}_3F_2(a,b,c;2,2c;1)=
 \frac a4\,{}_3F_2(a+1,b,c;3,2c;1)
 +\frac b4\,{}_3F_2(a,b+1,c;3,2c;1).
\]
Both terms on the right are evaluated by Watson's summation formula
 (16.4.6) \cite{DLMF}.
Since $T(c)$ is holomorphic at $c=2$, the difference of the two sums
extends across that point. At $c=3/2$ the continuation of the first sum is
\[
 \begin{gathered}
 -\pi\Gamma(a)\Gamma(b)\big[aD(x)+bD(-x)\big],\\
 D(x)=\frac{1}{\Gamma(2+x)\Gamma(1+x)\Gamma(3/2-x)\Gamma(1/2-x)}.
 \end{gathered}
\]
The duplication formula for $\Gamma(2+2x)$ and $\Gamma(2-2x)$
reduces this to the second term in the numerator of
\eqref{eq:closed-s0}.
\section{Homogeneous upper barriers}\label{sec:angular-upper}
We construct a homogeneous height of degree $n_s$ whose positive
superlevel sets have strictly positive outward curvature. To see why
the angular dependence matters, consider first $r^nq$, with $n=n_s=1+m_s$. On the sphere of
radius $\rho$ its level of height $t>0$ has angular coordinate
$t\rho^{-n}$ whenever that level is present. As $t\downarrow0$ its
normal displacement from the cone is, to first order,
$t\rho^{1-n}/2$. This is a multiple of the radial Jacobi field, so the
first variation cannot give a strict sign. We look for an angular
correction which preserves the slope at $q=0$ and gives the positive
curvature needed for an upper barrier. Far from the cone we can use
the strictly curved quadratic levels of $Q$. The choice of angular
power below brings these two requirements together.

\begin{theorem}\label{main}
Let $0<s<1$ and $n=1+m_s$, where $m_s\in(1,2)$ is the smaller root
of $J_s$. There is an odd increasing function $g_n$, with $g_n'(0)=1$,
such that the positive superlevel sets of $U(x)=r^n g_n(q)$ satisfy
\[
 H_s^{(8)}[\{U>a\}](x)>0\qquad\text{whenever }U(x)=a>0 .
\]
For $0<s\le1/2$ one can take $g_n(q)=q+Aq|q|^{n/2-1}$ for all
sufficiently large $A$. For the whole interval $0<s<1$ two successive
angular corrections suffice, as in \eqref{twosteps} below.
\end{theorem}
\subsection{Curvature near the cone}
For a radial normal displacement $w(\rho)$ with $w(1)=1$, denote the
Jacobi coefficient by $\mathcal J_s[w]$. It is the integral
\eqref{eq:jacobi-radial} with $\rho^{-m}$ replaced by $w(\rho)$.
Thus $\mathcal J_s[\rho^{-m}]=J_s(m)$. For the outward curvature in \eqref{outward} an inward normal
displacement contributes twice the Jacobi operator, as follows from
(1.5), (2.9) in \cite{lawson}.

By homogeneity we may work at unit radius. Fix $e\in S^3$ and write
\[
 x_t=\left(\sqrt{(1+t)/2}\,e,\sqrt{(1-t)/2}\,e\right),\qquad 0<t\le1 .
\]
For the moment take $U_A=r^n(q+Aq|q|^{\lambda-1})$.
The superlevel whose boundary contains $x_t$ is $E_{A,t}=\{U_A>t+At^\lambda\}$.
Set $k=A t^{\lambda-1}$. In polar variables $y=\rho\omega$ its boundary
in each sphere is given, when present, by
\begin{equation}\label{level}
 q(\omega)=t v_k(\rho),\qquad
 v_k+k v_k^\lambda=(1+k)\rho^{-n},\quad v_k>0 .
\end{equation}
For $k=0$ and $k=\infty$ the limiting functions are $\rho^{-n}$ and
$\rho^{-n/\lambda}$, respectively. In particular
$v_k(\rho)\le\rho^{-n}$ for $\rho\le1$ and
$v_k(\rho)\le\rho^{-n/\lambda}$ for $\rho\ge1$.

\begin{lemma}\label{first}
For fixed $0<s<1$, $2<n<3$ and $\lambda>1$, uniformly in $0\le k\le\infty$,
\[
 H_s^{(8)}[\{q(\omega)>t v_k(\rho)\}](x_t)
       =t|\Lambda|\,\mathcal J_s[\rho v_k(\rho)]+O_s(t^2)
       \quad(t\downarrow0).
\]
The constant may depend on $n,\lambda$.
\end{lemma}
\begin{proof}
Keep $k$ fixed during differentiation in $t$. At $t=0$ the sector has
zero curvature by symmetry. On each fixed annulus about $\rho=1$,
all spatial derivatives of $v_k$ are uniformly bounded. This follows
from \eqref{level} after division by $1+k$: the coefficient $k/(1+k)$
ranges over a compact interval and the derivative of the resulting
equation with respect to $v_k$ is bounded below there. Since
$|\nabla_{S^7}q|=2$ on the link, the boundary moves into $C$ with
normal speed $\rho v_k(\rho)/2$. Also $x_t$ moves normally at $t=0$.
The first variation is therefore the displayed Jacobi coefficient.

We justify differentiation since the normal displacement is unbounded.
Choose a smooth cutoff around $x_t$. Near $x_t$, rotate the tangent
plane to a fixed plane and write the surface as $z_8=\varphi(z',t)$
in coordinates centered at $x_t$. The height and slope vanish at
$z'=0$ for every $t$, so $|\partial_t^j\varphi|\le C|z'|^2$ for
$j=0,1,2$. Subtract the tangent halfspace. The first two derivatives
of the local integral are then bounded by $C\int_0^1 h^{-s}\,dh$,
including the term with a kernel derivative times
$(\partial_t\varphi)^2$.

Away from $x_t$, first integrate in $d=q(\omega)$, whose density is
$f(d)=3(1-d^2)/4$ on $[-1,1]$. Given $d$, write
$\omega=(\sqrt{(1+d)/2}\,\xi,\sqrt{(1-d)/2}\,\zeta)$ with independent
uniform $\xi,\zeta\in S^3$. Differentiating the endpoint
$d=t v_k(\rho)$ once gives a factor $v_k(\rho)$. The second derivative
contains $v_k^2$ times the $d$ derivative of the product of $f$ with
the conditional kernel average. This product is Lipschitz when extended
by zero, since $|\partial_d\omega|\le C(1-|d|)^{-1/2}$ and $f$
vanishes at both endpoints. For $\rho>2$ a derivative with respect to
$d$ contributes a factor $\rho$ from the argument of the kernel and an
additional factor $O(\rho^{-1})$ from its derivative. For $\rho<1/2$
the kernel is smooth and bounded. Derivatives of $x_t$ obey the same
bounds. After multiplication by the polar measure the second derivative
is bounded by
\[
 C\rho^{7-2n}\quad(0<\rho<1/2),\qquad
 C\rho^{-1-s}\quad(\rho>2).
\]
The Lipschitz bound also applies when $t v_k(\rho)$ crosses an endpoint
of $[-1,1]$. On the middle annulus the cutoff gives a uniform bound.
These estimates justify Taylor expansion and approximation by compactly
supported normal displacements.
\end{proof}

For $k=0$ the coefficient in Lemma~\ref{first} is $J_s(n-1)$.
For positive $k$ the correction changes the displacement on both sides
of $\rho=1$. On the larger spheres $\rho v_k$ is greater than
$\rho^{1-n}$, and on the smaller spheres it is less. Comparing each
radius with its reciprocal gives a condition under which the increase
on the larger spheres dominates.
\begin{lemma}\label{transition}
Suppose $m=n-1$ and
\[
                  n(\lambda-1)<6-s-2m.
\]
Then $\mathcal J_s[\rho v_k]\ge J_s(m)+c\min(k,1)$ for $0<k\le\infty$.
\end{lemma}
\begin{proof}
Write $x=\log\rho$, $z=k v_k^{\lambda-1}$ and
\[
 B(x)=\frac{\rho v_k}{\rho^{-m}}=\frac{1+k}{1+z}.
\]
For $0<k<\infty$ one has $B(0)=1$. Differentiating \eqref{level} gives,
with $L_0=n(\lambda-1)$,
\[
 B'(x)=\frac{(1+k)L_0 z}{(1+z)(1+\lambda z)}>0,\qquad
 \frac{d}{dx}\log B'(x)=
       -L_0\frac{1-\lambda z^2}{(1+\lambda z)^2}\ \ge -L_0 .
\]
For $x>0$, integrate $B'(y+x)\ge e^{-L_0x}B'(y)$ over $-x<y<0$:
\begin{equation}\label{ratio}
 B(x)-1\ge e^{-L_0x}\big(1-B(-x)\big).
\end{equation}
Put $D_0=6-s-2m$ and $\mathcal A_s(\rho)=
\mathbb E(1+\rho^2-2\rho T)^{-4-s/2}$, with $T$ as in Section~\ref{sec:gamma-indicial}.
Pair reciprocal radii in $\mathcal J_s[\rho v_k]-J_s(m)$.
For $\rho>1$ the integrand is exactly
\[
 \mathcal A_s(\rho)\rho^{s+m}
 \left\{\rho^{D_0}[B(\log\rho)-1]-[1-B(-\log\rho)]\right\}.
\]
By \eqref{ratio} it is nonnegative. On $2\le\rho\le3$ the expression
in braces is at least $(\rho^{D_0-L_0}-1)(1-B(-\log\rho))$.
Here $v_k(1/\rho)\ge\rho^{n/\lambda}$ and is at most $\rho^n$, so
\[
 1-B(-\log\rho)=
 \frac{k(v_k(1/\rho)^{\lambda-1}-1)}{1+k v_k(1/\rho)^{\lambda-1}}
 \ge c\min(k,1).
\]
Integration on this annulus gives the claim. The case $k=\infty$
follows by passage to the limit in the folded integral, using the
uniform annular derivative bounds and the bounds at both radial ends.
\end{proof}

We shall use the strict positivity of the curvature of
$\{Q>Q(x)\}$ for $Q(x)>0$. Write $y=x+\ell\omega$. For $d=Q(\omega)>0$
write $\omega=(a\xi,b\zeta)$ with $a^2-b^2=d$. Pair this direction with
the distribution obtained by interchanging $a,b$. Conditional on $d$,
the random variable $2(aX\cdot\xi-bY\cdot\zeta)$ has the law of $LZ$,
where $Z$ is a spherical coordinate on $S^3$, independent of $L$. By
the rotation invariance of the sum of the two vectors, we may take
\[
 L^2=4(a^2|X|^2+b^2|Y|^2+2ab|X||Y|W),
\]
with $W$ another spherical coordinate. The corresponding $L'$ after
interchanging $a,b$ can use the same $W$, so $L^2-(L')^2=4dQ(x)>0$.
Writing $F_Z$ for the distribution function of $Z$, the contribution to
outward curvature of the paired directions of radius $\ell$ is
proportional to $F_Z(\ell d/L')-F_Z(\ell d/L)\ge0$.
It is strictly positive for a set of positive measure for small $\ell$.
Here the cases of zero length are interpreted by limits. This calculation
uses $Q(y)-Q(x)=\ell LZ+\ell^2d$ and centered radial truncations, and
proves strict positivity at every point of a positive level.

\begin{proof}[Proof of the single correction for $0<s\le1/2$]
Take $n=1+m_s$ and $\lambda=n/2$. For $0<s\le1/2$,
$n(\lambda-1)<3/2<6-s-2m_s$. Also $1<\lambda<3/2$.
By the two lemmas, for $A\ge1$ and $t$ small the curvature is at least
\[
 c\,t\min(A t^{\lambda-1},1)-C t^2 .
\]
For $0<t<1$ the first term is at least $ct^\lambda$. Since
$\lambda<2$, the curvature is positive on some interval $(0,t_0)$
independent of $A\ge1$.

It remains to treat $t_0\le t\le1$. Divide $U_A$ by $A$ and let
$A\to\infty$. The limit is
$r^n q|q|^{\lambda-1}=\sgn(Q)|Q|^\lambda$ since $2\lambda=n$.
Consequently the limiting superlevels are precisely $\{Q>t\}$.
If $t_j\to t_*\in[t_0,1]$ and $A_j\to\infty$, the superlevels converge
almost everywhere and their boundaries converge in $C^2$ near
$x_{t_*}$, where the gradient is nonzero. Tangent subtraction and
tail integrability imply convergence of their curvatures. Since the quadratic superlevels have positive curvature, compactness
gives strict positivity for all $t\in[t_0,1]$ once $A$ is large.
Homogeneity gives the assertion at every positive level.
\end{proof}
\subsection{Two angular corrections for arbitrary order}
Fix $0<s<1$, put $n=1+m_s$, and set
\[
            p=\frac{2+n}{2},\qquad \lambda_1=p/2,\qquad \lambda_2=n/p.
\]
Both powers lie in $(1,2)$, with
$\lambda_1-\lambda_2=(n-2)^2/[4(n+2)]>0$. On $q\ge0$ define
\begin{equation}\label{twosteps}
 b(q)=q+A_1 q^{\lambda_1},\qquad
 g_n(q)=b(q)+A_2 b(q)^{\lambda_2}.
\end{equation}
Extend both functions by oddness. We choose $A_1$ first, then $A_2$.

Use the preceding argument at degree $p$ and exponent $\lambda_1$.
Its first-order coefficient is now $J_s(p-1)>0$, since $p<n$.
The inequality needed in Lemma~\ref{transition} holds:
$p(\lambda_1-1)<5/8$ and $6-s-2(p-1)>1$.
For small $t$ the curvature is therefore at least
$ct-Ct^2$. For $t$ bounded away from zero the limit as $A_1\to\infty$ reduces
to a quadratic superlevel since $2\lambda_1=p$. Thus we can fix $A_1$
such that all positive levels of $r^p b(q)$ have strictly positive
outward curvature.

At the second step let $q_*>0$ denote the angular coordinate of the
evaluation point on the unit sphere. Use $t=b(q_*)$ and
$k=A_2t^{\lambda_2-1}$. The boundary in a sphere of radius $\rho$
now has coordinate
\[
 d=b^{-1}(t v_k(\rho)),
\]
where \eqref{level} uses $n,\lambda_2$. The spherical section is empty if the endpoint exceeds one. We compare with $d=t v_k(\rho)$ and
center the two curvatures at $x_{b^{-1}(t)}$ and $x_t$, respectively.
For small $t$ the difference is $O_{A_1,s}(t^{\lambda_1})$, uniformly
in $k$. Indeed, for $h\ge0$, $0\le h-b^{-1}(h)\le A_1h^{\lambda_1}$,
which remains a bound on the difference of the clipped endpoints. On an
annulus around $\rho=1$, differentiating $b^{-1}(h)$ gives
$|\partial_h^j(b^{-1}(h)-h)|\le C h^{\lambda_1-j}$ for $0<h\ll1$ and
$0\le j\le3$. Thus the two boundaries differ in local $C^2$ by
$O(t^{\lambda_1})$, also after recentering and aligning their tangent
planes. Integration of their height difference from a common tangent
plane is bounded by $C t^{\lambda_1}\int_0^1 h^{-s}dh$. Away from the
center, moving the evaluation point changes the integral by
$O(t^{\lambda_1})$. Changing the endpoint contributes at most
$C(t v_k)^{\lambda_1}$ times the kernel and radial measure.
This bound is integrable at zero since $n\lambda_1<8$, and at infinity
by decay of the kernel.

At degree $n$, $6-s-2m_s>1$ and $n(\lambda_2-1)<3/5$.
The two lemmas now give the lower bound
\[
  c\,t\min(A_2 t^{\lambda_2-1},1)
       -C_{A_1,s}(t^{\lambda_1}+t^2).
\]
For $A_2\ge1$ and $t<1$ its positive term is at least $c t^{\lambda_2}$,
which dominates both errors on a fixed small interval. On the remaining
closed angular region division by $A_2$ gives, in the limit, the
function $\sgn(V)|V|^{\lambda_2}$ with $V=r^p b(q)$.
Its positive superlevels have the strict sign already established at the first
step. Local $C^2$ convergence and tail convergence give a finite choice
of $A_2$ by compactness. This proves Theorem~\ref{main} for every order.

\subsection{Dependence on the radial degree}\label{sec:frozen-path}
Keep $s$ fixed and $n=1+m_s$. For $2\le d\le n$, write
\[
 p(d)=(2+d)/2,\qquad \ell_1=p(d)/2,\qquad \ell_2=d/p(d).
\]
Use the odd angular functions
\[
 b_d(t)=t+B_1(d)t|t|^{\ell_1-1},\qquad
 g_d(t)=b_d(t)+B_2(d)b_d(t)|b_d(t)|^{\ell_2-1}.
\]
\begin{lemma}\label{path}
There are smooth nonnegative coefficients $B_i(d)$ which vanish for
$d$ close to $2$ and are constant away from a small interval at $2$.
They can be chosen so that the superlevel of $\rho^d g_d(q)$ through the
unit point of angle $q=t$ has curvature at least
\begin{equation}\label{famdrift}
                      c(n-d)t,\qquad 0<t\le1.
\end{equation}
At $d=n$ its curvature is strictly positive on every positive level.
\end{lemma}

\begin{proof}

We begin at the quadratic profile. For $d$ near 2, normalize
$g_d(tv)/g_d(t)$, for $t>0$. This quotient has the form
$(1-\gamma)B(v)+\gamma B(v)^{\ell_2}$ where
$B(v)=(1-\alpha)v+\alpha v^{\ell_1}$, $\alpha,\gamma\in[0,1]$.
It converges to $v$ in every $C^k$ on compact positive intervals,
uniformly in these parameters as $d\to2$. The equation for the level
is $q=t v(\rho)$, where this quotient equals $\rho^{-d}$.
Its solution is bounded by $\max(\rho^{-d},\rho^{-2})$ and converges
to $\rho^{-2}$ with locally uniform radial derivatives on positive
annuli. At a fixed positive angle the curvatures of the superlevels converge to those
of the quadratic superlevels, also when the limiting point is on the axis.
If a sequence of angles tends to zero, the normalized normal variation
formula of Lemma~\ref{first} gives $|\Lambda|J_s(1)>0$ as the
limit of curvature divided by angle. Indeed the proof of that lemma
uses only the locally uniform annular derivative bounds for $v$ and
the stated power bounds at the radial ends. Its $O(t^2)$ error is uniform by
the annular bounds and $\int_0^1\rho^{7-2d}d\rho<\infty$.
Thus there is an interval $[2,2+\delta]$ on which all nonnegative
coefficients are permissible. On $[2+\delta/2,n]$ use the two angular
corrections of \eqref{twosteps}, with constants uniform in $d$.
At the intermediate degree $\min_d J_s(p(d)-1)>0$. At degree $d$ the contribution $J_s(d-1)$ is at least $c(n-d)$,
since $J_s'$ is continuous and strictly negative on $[1,m_s]$.
Lemma~\ref{transition} supplies the additional positive term. Near the cone the additional
term $ct\min(B_2t^{\ell_2-1},1)$ absorbs $C(t^{\ell_1}+t^2)$.
The gaps $\ell_1-\ell_2$ and $6-s-2(d-1)-d(\ell_2-1)$ have positive minima
on this interval. Away from the cone the curvatures converge uniformly by
compactness. Choose first $B_1$, then $B_2$, on this compact interval.
Interpolate smoothly from zero to these constants on the overlap
$[2+\delta/2,2+\delta]$. This proves \eqref{famdrift}. In particular there is
$\nu>0$ independent of $d$ such that
\[
 \sup_{d,t>0}t^{-1-\nu}|(t\partial_t)^j
  \partial_d^k(g_d(t)-t)|<\infty\quad(0<t\le1)
\]
for every fixed $j,k$. Choose $\nu$ strictly below the minimum of $\ell_2(d)-1$ on the
support of the corrections. Each $d$ derivative of a power of $t$
introduces at most a factor $|\log t|$.
\end{proof}

\section{The global upper barrier}\label{uppersmooth}
We prove Theorem~\ref{global} by constructing a smooth upper barrier
whose graph has positive curvature throughout $C$ and whose height
has leading term $r^{n_s}g_{n_s}(q)$ at infinity. For the
homogeneous function of degree $n_s$, Section~\ref{sec:angular-upper}
gives strictly positive level curvature at each fixed angle in $C$.
The estimate degenerates as the angle tends to the cone. At degree
$d<n_s$, Lemma~\ref{path} gives the lower bound $c(n_s-d)q$ at unit
radius, all the way to $q=0$. We allow $d$ to vary so slowly that the
change across one annulus produces a smaller error than this bound.
At bounded radii we keep the quadratic graph. Its curvature can be
calculated directly.

\begin{theorem}\label{global}
Fix $0<s<1$, and let $n_s=1+m_s$ and $g_{n_s}$ be as in
Lemma~\ref{path}. There is a smooth $O(4)\times O(4)$-invariant
function $F_s$ on $\R^8$, odd under $X\leftrightarrow Y$, which
agrees with a positive multiple of $Q$ near the origin.
There is a constant $c_s>0$ such that, for every $x\in C$,
\begin{equation}\label{goalcurve}
 \mathcal H_s[F_s](x)\ge
 \frac{c_sQ(x)}{(1+r)^{2+s}(1+\log(1+r))^2}.
\end{equation}
The curvature vanishes on $\Sigma$ and has the opposite sign in the
other component. With an ambient dilation chosen to fix the leading
coefficient, one has $F_s(x)\ge r^{n_s}g_{n_s}(q)$ on $C$ and, for
all sufficiently large $r$,
\begin{equation}\label{goalheight}
 0\le F_s(x)-r^{n_s}g_{n_s}(q)
     \le C_s\frac{r^{n_s}q}{1+\log r},\qquad 0<q\le1 .
\end{equation}
\end{theorem}
\subsection{Choice of the height}
Write $n=1+m_s$. We use $g_d$ from Lemma~\ref{path} for
$2\le d\le n$. The symbol $v$ denotes the angular integration variable,
and $t=q(x)$ at the point where we evaluate the curvature. Constants
may depend on $s$.

Choose a smooth nondecreasing cutoff $\chi$ on $[0,\infty)$, equal to
zero on $[0,1]$ and to one on $[2,\infty)$. Smooth the angular functions
near the cone by setting
\begin{equation}\label{round}
 G(d,h,v)=v+\chi(|v|/h)\big(g_d(v)-v\big),\qquad 0<h<1/8 .
\end{equation}
In particular $G=v$ next to the cone. Since $g_d'\ge1$ and
$g_d(v)\ge v$ for $v\ge0$, one has $1\le G_v\le C$ on $[-1,1]$.
There is a $\nu>0$ such that
\begin{equation}\label{relround}
 |(v\partial_v)^i (G-g_d)|\le C_i h^\nu |v| .
\end{equation}
The same estimate holds after a fixed number of $\log h$ derivatives
and, on decreasing $\nu$ if necessary, $d$ derivatives. This follows
from the powers in $g_d$ and their bounds at the end of Lemma~\ref{path}.
At degrees close to two the angular function is identically $v$.

There are two requirements on the radial factor $a$. Its logarithmic
derivative must stay below $n$, to give positive curvature, and the
ratio $a(r)/r^n$ must have a finite positive limit. Thus the difference
$n-ra'(r)/a(r)$ should be positive and integrable with respect to
$dr/r$ near infinity. An inverse square in $\log r$ has both properties.
It also varies slowly enough on annuli for the level comparison below.

Let $V$ be a smooth nondecreasing function on $\R$, equal to one on
$(-\infty,0]$, equal to $1+u$ for $u\ge2$, with $V\ge1$ and bounded
derivatives of positive order. Choose $K$ with $K\nu>3$. We shall fix
a small $h_*>0$, then a small $\epsilon>0$, and finally a large $R_*$.
For $r>0$ set
\begin{equation}\label{radial}
 \begin{split}
 L_r&=V(\epsilon\log(r/R_*)),\qquad
 D_r=(n-2)L_r^{-2},\qquad d_r=n-D_r,\qquad h_r=h_*L_r^{-K},\\
 \frac{d\log a(r)}{d\log r}&=d_r,\qquad a(r)=r^2\quad(r\le R_*),\\
 F(x)&=a(r)G(d_r,h_r,q(x)),\qquad F(0)=0 .
 \end{split}
\end{equation}
The exponent in \eqref{radial} is the logarithmic derivative of the
radial factor $a$; the angular function also varies with $r$.
The function $F$ is smooth on $\R^8$ and equals $Q(x)=|X|^2-|Y|^2$
on $B_{R_*}$. Since $\int_{R_*}^\infty D_r\,dr/r<\infty$, there is
a constant $c_\infty>0$ such that $a(r)/r^n\to c_\infty$.
Moreover
\begin{equation}\label{angular-asymp}
 \sup_{0<|v|\le1}\left|
 \frac{G(d_r,h_r,v)-g_n(v)}{v}\right|\le C(D_r+h_r^\nu)\to0 .
\end{equation}
For $\epsilon\log(r/R_*)\ge2$, integration of \eqref{radial} gives
\[
          a(r)=c_\infty r^n
            \exp\left(\frac{n-2}{\epsilon L_r}\right).
\]

We next prove the lower bound in \eqref{goalheight}. Since $h_R^\nu\le
C D_R$, equation \eqref{angular-asymp} and $G(d_R,h_R,v)\ge v$ give
$g_n(v)/G(d_R,h_R,v)\le1+C D_R$ for $v>0$, with $C$ independent
of $\epsilon$ and $R_*$. Direct differentiation gives
$|\partial_{\log R}\log D_R|\le C_0\epsilon$. It follows that
\[
 \log\frac{a(R)}{c_\infty R^n}
       =\int_R^\infty D_r\,\frac{dr}{r}
       \ge \frac{D_R}{C_0\epsilon}.
\]
Choosing $\epsilon$ small enough, the exponential of the right-hand
side is at least $1+C D_R$. This proves
$F(x)\ge c_\infty r^n g_n(q)$ throughout $C$. At large $r$ the
explicit formula for $a$ and \eqref{angular-asymp} give
$F(x)-c_\infty r^n g_n(q)=O_s(c_\infty r^n q/L_r)$ uniformly in $q$.

\subsection{Curvature of the dilated level sets}\label{upperfreeze}
For $R>0$ and $\rho=|y|$ define
\[
 P_R(\rho)=\frac{a(R\rho)}{a(R)},\qquad
 W_R(y)=P_R(\rho)G(d_{R\rho},h_{R\rho},q(y)).
\]
Let $C_R(t)$ be the outward curvature in $\R^8$ at $x_t$ of
$\{W_R>G(d_R,h_R,t)\}$ and let $C_R^0(t)$ be the curvature there of
the homogeneous comparison set $\{\rho^{d_R}g_{d_R}(q(y))>g_{d_R}(t)\}$.
The point $x_t$ has unit radius and $q(x_t)=t$, as in Section~\ref{sec:angular-upper}.
We claim that
\begin{equation}\label{movingcap}
       |C_R(t)-C_R^0(t)|
           \le C(\epsilon+h_*^\nu)D_Rt,\qquad 0<t\le1 ,
\end{equation}
where $C$ is independent of $\epsilon,h_*,R_*,R$.

Write $z=\log\rho$. Differentiating $V^{-2}$ shows that
$|\partial_{\log R}^j d_R|\le C_j\epsilon^j D_R$ for $1\le j\le4$.
Since $|\partial_{\log R}\log D_R|\le C\epsilon$, we obtain
\begin{align}
 |d_{R\rho}-d_R| &\le C\epsilon D_R |z|e^{C\epsilon|z|},
       \qquad h_{R\rho}^\nu\le C h_*^\nu D_R e^{C\epsilon|z|},
       \label{freeze1}\\
 |\log P_R(\rho)-d_Rz|&\le C\epsilon D_R z^2e^{C\epsilon|z|}.
       \label{freeze2}
\end{align}
On each fixed annulus around $\rho=1$, the corresponding differences
and their first three $\log\rho$ derivatives are bounded by
$C\epsilon D_R$ for the radial terms and $Ch_*^\nu D_R$ for the
angular smoothing. For all $\rho$, the ratio $P_R(\rho)$ lies between
$\min(\rho^2,\rho^n)$ and $\max(\rho^2,\rho^n)$.

The angular endpoints of the two sets on a sphere of radius $\rho$ satisfy
\[
 G(d_{R\rho},h_{R\rho},v)=G(d_R,h_R,t)/P_R(\rho),
 \qquad g_{d_R}(v)=g_{d_R}(t)\rho^{-d_R}.
\]
Clip each endpoint to $[0,1]$. Since the derivatives in $v$ are at
least one, \eqref{freeze1}--\eqref{freeze2} and \eqref{relround}
bound the difference by
\begin{equation}\label{endpoint}
 C(\epsilon+h_*^\nu)D_R\,t\,
 \max(\rho^{-2},\rho^{-n})(1+|z|^2)e^{C\epsilon |z|}.
\end{equation}
Indeed, both endpoints are at most $Ct\max(\rho^{-2},\rho^{-n})$ after
truncation to $[0,1]$. The inverse functions are $1$-Lipschitz.
We therefore bound the difference of the right sides, then the
difference of the left sides at the same truncated endpoint.
For the radial factors use
$|u-v|\le\max(u,v)|\log(u/v)|$ for $u,v>0$. Truncation also covers
spheres on which a section is empty.

Choose a smooth cutoff around $x_t$. For the complementary cutoff, integrate
\eqref{endpoint} against the radial measure and the supremum of the
cutoff kernel, using $3(1-v^2)/4\le3/4$. Apart from logarithmic
factors the resulting integrand is bounded by $C\rho^{7-n-C\epsilon}$
at zero and $C\rho^{-3-s+C\epsilon}$ at infinity. For $\epsilon$ small
these bounds are integrable and give \eqref{movingcap} for this part.

For the local integral first suppose $0<t\le t_0$, with $t_0$ a small
fixed constant. Write the two angular endpoints as $v=t w$ and divide
their equations by $t$. For $|\log\rho|$ small, $w$ belongs to a fixed
compact subinterval of $(0,\infty)$, by the two-sided bounds on the
angular derivatives. On this interval the difference of the normalized
equations in $C^3$ with respect to $(w,\log\rho)$ is
$O((\epsilon+h_*^\nu)D_R)$. Indeed
$\partial_w$ on functions of $tw$ can be expressed by $w^{-1}v\partial_v$,
and the bounds \eqref{relround} and Lemma~\ref{path} apply after any
of the derivatives needed here. The $\log h_{R\rho}$ derivatives
are bounded and $|\partial_{\log\rho}^j d_{R\rho}|
\le C\epsilon D_R$ on this annulus. The normalized equations have
uniformly positive derivatives in $w$ and bounded derivatives of the
next order. Implicit differentiation gives a $C^2$ difference of the
unnormalized boundary parametrizations bounded by
$C t(\epsilon+h_*^\nu)D_R$. They have uniform local $C^3$ bounds.
In using these parametrizations the two $S^3$ coordinates and the
radius are regular since the angular endpoint stays away from $\pm1$.
For $t\ge t_0$ use the radius as dependent variable in coordinates on
$S^7$. The reference radial derivative at the center is $d_Rg_{d_R}(t)
\ge 2t_0$. On a fixed neighborhood it stays positive in both profiles.
Their $C^3$ difference there is $O((\epsilon+h_*^\nu)D_R)$ by the
same estimates, now away from $q=0$. This includes the axis.

To pass to curvature, center both surfaces and rotate their tangent
planes to a fixed plane. The rotations may be chosen to differ by
$O(t(\epsilon+h_*^\nu)D_R)$. Uniform $C^3$ bounds show that the
normal graphs then differ in $C^2$ by this same order. Their values
and slopes vanish at the center, so their heights differ by at most
$Ct(\epsilon+h_*^\nu)D_R|z'|^2$. A radial cutoff and tangent
subtraction bound the local integral by this constant times
$\int_0^1 u^{-s}\,du$. This proves \eqref{movingcap}. By
Lemma~\ref{path} we may now fix $h_*$ small and then $\epsilon$ small
so that
\begin{equation}\label{baseresult}
                    C_R(t)\ge cD_Rt\qquad(0<t\le1,\ R>0).
\end{equation}
\subsection{Curvature of the graph}\label{uppergraph}
Put $\eta_R=R/a(R)$. After an ambient dilation by $1/R$ and a vertical
translation, the subgraph is
\[
 E_{\eta,\theta}=\{(y,z): W_R(y)>G(d_R,h_R,\cos(2\theta))+\eta z\},
 \qquad\eta=\eta_R .
\]
For $0\le\theta\le\pi/4$, put
$\omega_\theta=(\cos\theta\,e,\sin\theta\,e)$, so
$t=q(\omega_\theta)=\cos(2\theta)$. Denote the curvature of this
set at $(\omega_\theta,0)$ by $M_R(\eta,\theta)$. Then
\[
 M_R(0,\theta)=k_s C_R(t),\quad k_s=\int_\R(1+z^2)^{-(9+s)/2}\,dz,
 \qquad M_R(\eta_R,\theta)=R^s\mathcal H_s[F](R\omega_\theta).
\]
If $R\ge1$ we have $a(R)\ge R^2$ and $\eta_R\le R^{-1}$.
We prove that, for any fixed $\sigma>0$, there is $R_0$ independent
of $R_*\ge1$ such that
\begin{equation}\label{finite}
 |M_R(\eta_R,\theta)-M_R(0,\theta)|\le \sigma D_R\cos(2\theta)
                       \quad(R\ge R_0).
\end{equation}
At fixed $R$ and positive $q$, setting $\eta=0$ gives the cylinder
over the horizontal level. To transfer the sign of the cylinder curvature to the graph,
an error bound of order $o(D_R)$ suffices on each closed sector inside
$C$. Near $\theta=\pi/4$ the lower bound in \eqref{baseresult} has the
additional factor $\cos(2\theta)$, which can be arbitrarily small at
any fixed $R$. The two curvatures agree exactly at $\theta=\pi/4$, by oddness.
We differentiate their difference in $\theta$ and integrate back from
that angle. Since $\pi/4-\theta\le(\pi/4)\cos(2\theta)$, a bound
$(4/\pi)\sigma D_R$ for the derivative gives \eqref{finite} even in
the region $q\le\eta_R$.

Fix $h_*$ and $\epsilon$ as above. Every fixed number of spatial derivatives of $W_R$ on a fixed annulus
around the unit sphere is bounded by a power of $L_R$ times a fixed
constant, independently of $R_*$. This follows from \eqref{radial},
the cutoff in \eqref{round}, and $h_{R\rho}^{-1}\le C L_R^K$ there.
The horizontal gradient of $W_R$ is bounded below at each evaluation
point. For $|t|\le1/2$ its spherical gradient has length at least
$2\sqrt{1-t^2}$, while for $t\ge1/2$ the radial derivative
$d_R G+O(\epsilon)$ is bounded below. This holds for both
$\eta=\eta_R$ and $\eta=0$.

Use a smooth radial ambient cutoff at distance $b=c_0L_R^{-N}$ from
the center. The local normal graph, after rotating the tangent plane
and recentering, has derivatives through order two in the tangential
variables, also after one $\theta$ derivative, bounded by $CL_R^P$.
It exists on a ball of radius at least $cL_R^{-P}$, uniformly for
$0\le\eta\le1$. These bounds follow by implicit differentiation, using the lower
gradient bound and increasing $P$ if needed. Rotations can be chosen smoothly on parameter neighborhoods.
The graph function and its $\theta$ derivative vanish to second order
at the tangential origin. Thus the local curvature and its derivative
are bounded by $C L_R^P b^{1-s}$ after subtracting the tangent plane.
Choose $N>P$ with $N(1-s)>P+2$ and $c_0$ sufficiently small. These
bounds are then an arbitrarily small fixed multiple of $D_R$.

Let $K_b(y-\omega_\theta,z)$ denote the ambient kernel multiplied by the
complementary cutoff. Differentiate the remaining signed integral at
fixed $y,z$. One term differentiates $K_b$. The other is obtained by
integrating first in $v=q(y)$ and differentiating the endpoint.
Up to $2|S^7|\,\partial_\theta G(d_R,h_R,t)$, the endpoint term
integrated in $(\rho,z)$ has density
\begin{equation}\label{movingendpoint}
 \frac{\rho^7}{P_R(\rho)}
 \frac{f_7(v)}{G_v(d_{R\rho},h_{R\rho},v)}
 \,\mathbb E_{\xi,\zeta}K_b(\rho\omega(v)-\omega_\theta,z),
 \qquad f_7(v)=\tfrac34(1-v^2).
\end{equation}
Here $\omega(v)=(\sqrt{(1+v)/2}\,\xi,\sqrt{(1-v)/2}\,\zeta)$,
$\xi,\zeta$ are independent uniform on $S^3$, and the endpoint solves
\[
 G(d_{R\rho},h_{R\rho},v)
       =[G(d_R,h_R,t)+\eta z]/P_R(\rho).
\]
The density is zero if the right side is outside the angular range.
It is continuous at the endpoints because $f_7(\pm1)=0$.

We bound the tails uniformly. For $U\ge4$, the integral of
\eqref{movingendpoint} over $\rho\notin[U^{-1},U]$ is at most
$C(U^{-(8-n)}+U^{-s})$. For $\rho<1/2$ use
$P_R^{-1}\le\rho^{-n}$ and bound the kernel by
$C(1+|z|)^{-9-s}$. For $\rho>2$ use $P_R^{-1}\le1$ and
$C(\rho+|z|)^{-9-s}$. The same tail estimate holds for the term
containing the derivative of $K_b$. Over $|z|>U$ both integrals are
bounded by $CU^{-s}$. Indeed, for $\rho\le1$ we integrate
$\rho^{7-n}$, and for $\rho\ge1$ we bound $P_R^{-1}$ by one and
integrate the ambient kernel. Take $U=C_0 L_R^{N_1}$ with
$N_1\min(8-n,s)>2$. By choosing $C_0$ large, these contributions
are bounded by any prescribed multiple of $D_R$.

On $U^{-1}\le\rho\le U$, $|z|\le U$, the kernel derivatives,
$\rho$ and $P_R^{-1}$ are bounded by fixed powers of $L_R$ times a constant.
The same is true of $1/h_{R\rho}$, since
$L_{R\rho}\le C(L_R+|\log\rho|)$. The endpoint factor following
$\rho^7/P_R$ in \eqref{movingendpoint} is Lipschitz in the argument
of the angular inverse with such a bound. Indeed $G_v\ge1$,
$G_{vv}$ has the stated polynomial bound, and
$f_7(v)|\partial_v\omega(v)|$ is bounded. Extension by zero at the
endpoints preserves the Lipschitz bound. Replacing $\eta_R$ by zero
therefore gives an error of at most $C L_R^{P_1}\eta_R$ after integration, where
$P_1$ also accounts for the volume of this region. In the term
differentiating $K_b$, the same replacement changes the sign on an
angular interval of length at most $C|\eta_R z|/P_R(\rho)$, giving
the same estimate. The local and tail bounds also justify the
differentiations by truncation. Since $L_R\le C(1+\log R)$ for
$R\ge1$, this last error is at most an arbitrarily small multiple of
$D_R$ on increasing $R_0$, uniformly in $R_*$. This proves \eqref{finite}.
Choosing $\sigma$ less than half the constant from \eqref{baseresult}
times $k_s$, we have proved
\begin{equation}\label{endbound}
 \mathcal H_s[F](x)\ge c\, r^{-s}D_r q(x)
       \qquad (r\ge R_0,\quad q(x)>0).
\end{equation}

\subsection*{Curvature on a fixed ball}
It remains to choose $R_*$. We first show that, on each $B_M$,
$\mathcal H_s[Q](x)\ge b_{s,M}Q(x)$ when $Q(x)>0$, for some
$b_{s,M}>0$. Integrating in the vertical variable gives the primitive
$G_0(w)=\int_0^w(1+z^2)^{-\gamma}\,dz$, with $\gamma=(9+s)/2$.
Set $y=x+\rho\omega$ in the resulting base integral and use the
coupling from Section~\ref{sec:angular-upper}. For $d=q(\omega)>0$ pair the conditional
orbit with its interchanged orbit. Their combined contribution, up to
the positive weight $2|S^7|\rho^{-1-s} f_7(d)$, is
\[
 \mathbb E\big[B(|L'Z|,\rho d)-B(|LZ|,\rho d)\big],\qquad
 B(w,v)=\tfrac12\{G_0(v+w)+G_0(v-w)\},
\]
where $L^2-(L')^2=4dQ(x)$ and $\mathbb E Z^2=1/4$.
For $v>0$ one has
\[
 -\partial_{w^2}B(w,v)
  =\frac{\gamma v}{2}\int_{-1}^1
        (1+v^2+w^2+2vwh)^{-\gamma-1}\,dh>0 .
\]
Thus every pair is nonnegative. Restricting to $1\le\rho\le2$ and
$1/4\le d\le1/2$ gives the required lower bound by a constant times
$Q(x)$, since $w\le2M$. The angular integral of the tangent graph
vanishes, so the paired radial computation is legitimate at zero.

Take $R_*>2R_0$ and compare at the common center $(x,Q(x))$ for
$|x|\le R_0$. The difference $B_*(x)=\mathcal H_s[F](x)-\mathcal H_s[Q](x)$
is an integral over $|y|>R_*$, where the two subgraphs can differ.
The first and second derivatives of the translated kernel
on this region have integrals bounded by $C_sR_*^{-1-s}$ and
$C_sR_*^{-2-s}$, uniformly in the vertical center. The chain rule gives
\[
 \|D^2 B_*\|_{L^\infty(B_{R_0})}
       \le C_s\big[(1+R_0)^2R_*^{-2-s}+R_*^{-1-s}\big].
\]
To estimate the error near the cone, observe that
$b(v,w)=B_*(ve,we)$ is even in $v$ and vanishes at $v=w$.
For $v\ge w$ integrate $\partial_v b$ from $w$ to $v$, using
$|\partial_v b(z,w)|\le z\|D^2B_*\|_\infty$.
It follows that $|B_*(x)|\le \frac12Q(x)\|D^2 B_*\|_\infty$.
Increasing $R_*$ now gives $\mathcal H_s[F]\ge b_{s,R_0}Q/2$ throughout
$C\cap B_{R_0}$. Together with \eqref{endbound} this proves the graph
inequality at every positive radius. The curvature vanishes on $\Sigma$
and reverses sign in the other chamber by the two rotation groups and
the interchange of factors combined with reflection of the vertical axis.

Finally, an ambient dilation replaces $F(x)$ by $a F(x/a)$ and
preserves the curvature inequality with a changed positive constant.
Taking $a=c_\infty^{1/(n-1)}$ normalizes the leading coefficient in
\eqref{angular-asymp} to one and gives \eqref{goalheight}. For $r\ge R_0$,
$D_r\ge c_s(1+\log(1+r))^{-2}$ and $q=Q/r^2$. The estimates on $B_{R_0}$ and on its exterior give \eqref{goalcurve}, also after
this fixed dilation. This proves Theorem~\ref{global}.

\section{The lower barrier}\label{sec:lower}
We construct a lower barrier which lies below $F_s$ in $C$ and grows
at the same rate on each closed sector inside $C$. Its graph must
have negative curvature wherever the lower barrier is positive.
For this sign we start with the quartic levels of
\[
                \Phi=|X|^4-|Y|^4=r^4q.
\]
Let $|x_t|=1$ and $q(x_t)=t>0$. By Lemma~\ref{quartic-both},
\begin{equation}\label{quartic}
 H_s^{(8)}[\{\Phi>t\}](x_t)=-K_s(t)\le-|S^7|t/200 .
\end{equation}
On a sphere of radius $\rho$, a quartic level through $x_t$ has
angular coordinate $t\rho^{-4}$. A level of $r^dq$ through the same
point has coordinate $t\rho^{-d}$. We want to combine these two
displacements while retaining their common value $t$ at $\rho=1$.
This suggests prescribing $q$ as a function of the height on the unit
sphere. With the inverse chosen below, the two powers of $\rho$ occur
linearly in the level equation, and we can read their contributions
to the first variation separately.
Set $n=n_s$. Choose $\delta>0$ so that $n+\delta<3$ and $n+\delta-1<(6-s)/2$. For $d\in[n,n+\delta]$ let
$\ell(d)=4/d$ and let $l_d$ be the odd inverse of
\[
                z\longmapsto z+A z|z|^{\ell(d)-1},
                \qquad A\ge1 .
\]
Thus $0<l_d(t)\le t$ when $0<t\le1$.
\begin{lemma}\label{lowerhom}
There are $A=A_s$ and $c>0$ such that the outward curvature of the
superlevel of $r^d l_d(q)$ through $x_t$ is at most
\[
               -c\{(d-n)t+t^{4/n}\},
                  \qquad n\le d\le n+\delta,\quad 0<t\le1 .
\]
\end{lemma}
\begin{proof}
Set $z=l_d(t)$ and $\alpha=A z^{\ell(d)}/t$, so that $z=(1-\alpha)t$.
On the sphere of radius $\rho$, the superlevel is given by
\[
 q>t v(\rho),\qquad v(\rho)=(1-\alpha)\rho^{-d}+\alpha\rho^{-4}.
\]
This follows by inverting $l_d(q)=z\rho^{-d}$. The first normal variation is therefore linear in $\alpha$. Lemma~\ref{first}, with the remainder estimate
below, gives the curvature at $x_t$ as
\begin{equation}\label{lowerlinear}
 |\Lambda|t\{(1-\alpha)J_s(d-1)+\alpha J_s(3)\}
              +O_s\big(t^2(1+|\log t|)\big).
\end{equation}
For the remainder, fix $d,\alpha$ and vary $t$ with $v$ held fixed. On every annulus about $\rho=1$, the derivatives of $v$ of any
fixed order are uniformly bounded. After subtraction of the tangent plane, the local remainder is $O_s(t^2)$ as in Lemma~\ref{first}.
In the far integral at $\rho<1/2$ the angular density times the
conditional kernel, extended by zero past the endpoints, is uniformly
Lipschitz in the endpoint. The remainder there is bounded by a
constant times $\min((t v)^2,t v)$, plus integrable terms of order
$t^2(1+v)$. The quadratic bound follows from the Lipschitz estimate and the linear bound from the bounded first derivative. For $0<\rho<1/2$ we have $v\le\rho^{-4}$. The linear estimate
suffices next to the vertex. Farther out we use the quadratic estimate,
which is borderline for the quartic power in eight dimensions. For
$t$ small the two contributions are bounded by
\[
 C_s t\int_0^{t^{1/4}}\rho^3\,d\rho
 +C_s t^2\int_{t^{1/4}}^{1/2}\frac{d\rho}{\rho}
 \le C_s t^2(1+|\log t|).
\] The bound at infinity is the same as in
Lemma~\ref{first}. The corresponding normal speed is $\rho v(\rho)/2$, as in Lemma~\ref{first}.

Since $J_s$ has a simple zero at $n-1$ and is decreasing up to $(6-s)/2$, $J_s(d-1)\le-c(d-n)$. The reflected root is $6-s-m_s>3$.
Hence $J_s(3)<0$, and the coefficient in braces in \eqref{lowerlinear} is at most
$-c((d-n)+\alpha)$, reducing $c$ if necessary.
If $\alpha<1/2$, then $z>t/2$ and
$\alpha\ge 2^{-4/n}t^{4/n-1}$. For $\alpha\ge1/2$ this last
bound also holds. Since $4/n<2$, the negative term dominates the
remainder for $0<t<t_0$, uniformly in $d$ and $A\ge1$.
On $[t_0,1]$ we have $\alpha\to1$ uniformly in $t,d$ as $A\to\infty$.
The endpoints converge to $t\rho^{-4}$. The sets converge almost everywhere to the quartic superlevels, and their boundaries converge in $C^2$ near $x_t$. At the axis one may solve for $\rho$ since the radial
derivative of the endpoint has magnitude at least $2t_0$ at $\rho=1$.
Compactness and \eqref{quartic} give a single $A$ for $t_0\le t\le1$ and $n\le d\le n+\delta$.
\end{proof}

\subsection{Construction of the lower barrier}\label{sec:lowergraph}
With $A$ now fixed, there is $c_A>0$ such that
$c_A\le l'_d(v)\le1$ on $[-1,1]$. Choose a fixed
$0<\nu<4/(n+\delta)-1$. On $0<v\le1$ one has
\begin{equation}\label{inversesymb}
  |(v\partial_v)^j\partial_d^k(l_d(v)-v)|\le C_{jk}v^{1+\nu}
\end{equation}
for every fixed $j,k$. Indeed, write $l_d(v)=v w$, where
$w+A v^{\ell(d)-1}w^{\ell(d)}=1$ and $c_A\le w\le1$.
Each differentiation in $d$ introduces at most a power of $|\log v|$, which gives \eqref{inversesymb} by implicit differentiation.
Use the cutoff $\chi$ of \eqref{round} and put
\[
 G_-(d,h,v)=v+\chi(|v|/h)(l_d(v)-v).
\]
By \eqref{inversesymb} its derivative in $v$ is bounded below by
$c_A/2$ for $h$ small. For $0<v\le1$ we have $c_A v\le G_-\le v$.

Take the function $V$ of Section~\ref{uppersmooth} and set
\begin{align}
 L_r&=V(\epsilon\log r),\quad D_r=\delta L_r^{-2},\quad d_r=n+D_r,
      \quad h_r=h_* L_r^{-K},\qquad K\nu>3,\notag\\
 a(r)&=r^n\exp\left(-\int_r^\infty D_u\frac{du}{u}\right),\qquad
 f(x)=a(r)G_-(d_r,h_r,q(x)),\quad f(0)=0 .\label{lowerheight}
\end{align}
We have $ra'(r)/a(r)=d_r$, $a(r)\le r^n$ and
$a(r)/r^n\to1$. In particular $f(x)\le r^nq\le F_s(x)$ on $C$,
by Theorem~\ref{global} and $g_n(q)\ge q$. Here $F_s$ denotes the
normalized upper graph.

We first estimate the curvature of the levels of $f$. At radius $R$ put $P_R=a(R\rho)/a(R)$ and form $W_R$ as in Section~\ref{upperfreeze}
with $G_-$ in place of $G$. The bounds \eqref{freeze1}--\eqref{freeze2}
follow with $D_R=\delta L_R^{-2}$. The exponents bounding $P_R$ are
now $n$ and $n+\delta$. Since $\partial_vG_-\ge c_A/2$, the displacement of the angular endpoint is bounded by $2/c_A$ times the change in the defining equation. Thus the bound
\eqref{endpoint} holds with
$\max(\rho^{-n},\rho^{-n-\delta})$ in place of
$\max(\rho^{-2},\rho^{-n})$. At zero the radial majorant is of order
$\rho^{7-n-\delta-C\epsilon}(1+|\log\rho|^2)$. At infinity it is of
order $\rho^{-1-s-n+C\epsilon}(1+|\log\rho|^2)$.
In the local integral for small $t$ we use $v=t w$ and \eqref{inversesymb}. At large $t$ the radial derivative is bounded
below by a positive constant on a fixed neighborhood of the center.
The proof of \eqref{movingcap} therefore applies with error bounded
by $C_s(\epsilon+h_*^\nu)D_Rt$. Choosing first $h_*$ and then
$\epsilon$ small, Lemma~\ref{lowerhom} gives
\[
 H_s^{(8)}[\{W_R>G_-(d_R,h_R,t)\}](x_t)\le-c_sD_Rt .
\]

For the curvature of the graph take $\eta_R=R/a(R)=O(R^{1-n})$ at
large $R$. The argument for \eqref{finite} needs the two-sided
angular derivative bounds, polynomial bounds in $L_R$ on the higher
derivatives on the unit annulus, and a positive lower bound for the absolute radial derivative in the level equation near the axis. All follow from \eqref{inversesymb} and \eqref{lowerheight}.
In the small-$\rho$ part of \eqref{movingendpoint}, $P_R^{-1}$ is
bounded by $\rho^{-n-\delta}$, so the corresponding tail of the
derivative is $O(U^{-(8-n-\delta)})$. The kernel tail at infinity is
$O(U^{-s})$. On the intermediate region the error is at most
$C L_R^{P_1}\eta_R=o(D_R)$. At $t=0$ both curvatures vanish by symmetry.
Integrating the angular derivative estimate as in Section~\ref{uppergraph} yields
\begin{equation}\label{lowerend}
      \mathcal H_s[f](x)\le-c_s r^{-s}D_r q(x),
                \qquad r\ge R_0,\quad q(x)>0 .
\end{equation}
The factor $q$ in \eqref{lowerend} is uniform up to the cone.

To obtain the barrier inside $B_{R_0}$, choose $M>\sup_{B_{R_0}}|f|$. Define the odd height
\begin{equation}\label{soft}
        L(x)=\operatorname{sgn}(f(x))\,(|f(x)|-M)_+ .
\end{equation}
It is locally Lipschitz and vanishes on $B_{R_0}$.
At each $x\in C$ with $L(x)>0$, we have $L(x)=f(x)-M$ and $|x|>R_0$.
For every $y\in\R^8$ we have $L(y)\ge f(y)-M$.
Hence $E_L$ contains the entire subgraph of $f-M$ and their boundaries
agree near $(x,L(x))$. Monotonicity of the curvature at
contact and \eqref{lowerend} give $\mathcal H_s[L](x)<0$ there.
On $C$ we have, for all sufficiently large $r$,
\begin{equation}\label{lowergrowth}
            c_s r^n q-M\le L(x)\le F_s(x)\le C_s r^n q .
\end{equation}
The ordering $L\le F_s$ holds throughout $C$ and reverses on the
other side of the cone. To compare on $\{L=0\}\cap C$ it will
suffice to prove that the minimizing height is nonnegative in $C$.

\section{Comparison and passage to the limit}\label{exhaustion}
We complete the proof of Theorem~\ref{graphmain}. We first show that
the minimizing graphs on balls lie between the two barriers on $C$.
These bounds allow us to pass to an entire graph and determine the
limit of its subgraph under dilations at infinity.

Write $x^*=(Y,X)$ for $x=(X,Y)$. The barriers $L$ and $U=F_s$ are
invariant under $O(4)\times O(4)$ and odd under $x\mapsto x^*$.
On $C$ they satisfy $0\le L\le U$ and
\[
 \mathcal H_s[U]\ge0\quad\hbox{in }C,\qquad
 \mathcal H_s[L]\le0\quad\hbox{in }C\cap\{L>0\}.
\]
The upper barrier is smooth everywhere. The lower barrier is locally
Lipschitz and smooth in $C\cap\{L>0\}$.
We take the exterior datum $U$ on $\mathbb R^8\setminus B_R$.
The datum is bounded on a finite exterior collar of the ball, which
suffices for the Dirichlet theorem of Cozzi and Lombardini,
 Theorems~1.10 and~1.11 in \cite{CLgraph}. It gives a unique minimizing
height $u_R$ in $B_R$, bounded and smooth there. Uniqueness gives both
rotation invariance and oddness.

We need an order comparison on one side of $\Sigma$. Taking the
ordinary maximum of $u_R$ and $U$ on all of $\mathbb R^8$ would destroy
oddness. Taking the maximum on $C$ and extending by oddness exchanges
the maximum and the minimum on the other side. Its effect on the
energy depends on the relative sizes of the interactions between two
orbits in $C$ and between one orbit and the reflection of the other.
We compute these two kernels first.
Fix $r_1>r_2\ge0$, $t_1>t_2\ge0$ and $e\in S^3$. For
$x=(r_1e,r_2e)$ and $y=(t_1\xi,t_2\zeta)$, with $\xi,\zeta$
independent and uniform on $S^3$, let $K_+(h)$ be the average of
$(|x-y|^2+h^2)^{-(9+s)/2}$. Let $K_-(h)$ be the average after
interchanging $t_1,t_2$. Then
\begin{equation}\label{order-orbits}
                 K_+(h)\ge K_-(h)\qquad (h\in\mathbb R).
\end{equation}
Indeed, the scalar product in the squared distance has the distribution
of $AZ$, where $Z$ is a first coordinate on $S^3$, independent of
$A$, and $A=|r_1t_1\xi+r_2t_2\zeta|$ for independent uniform
$\xi,\zeta\in S^3$. In the interchanged orbit one may use
$A'=|r_1t_2\xi+r_2t_1\zeta|$ on the same probability space. Then
$A^2-(A')^2=(r_1^2-r_2^2)(t_1^2-t_2^2)>0$. For a fixed squared
radius sum and $h$, the kernel is strictly convex in the scalar product. Its average against the symmetric law of $Z$ is strictly increasing with $A$. This proves \eqref{order-orbits}, with strict inequality for distinct radial pairs. Both kernels decrease with $|h|$.

To compare energies with the superlinear exterior datum, put $b=|x-y|$ and
\[
 \Psi_b(t)=\int_0^{|t|}(|t|-h)(b^2+h^2)^{-(9+s)/2}\,dh .
\]
For two heights $v,w$ agreeing outside $B_R$ define
\[
 \Delta_R(v,w)=\iint_{(\mathbb R^8)^2\setminus(B_R^c)^2}
  \big[\Psi_b(v(x)-v(y))-\Psi_b(w(x)-w(y))\big]\,dx\,dy .
\]
Since $|\Psi'_b|\le C_s b^{-8-s}$, the difference is absolutely
integrable whenever $v-w\in W^{s,1}(\mathbb R^8)$. It gives the
variational comparison for subgraphs in  Sections~5--7 \cite{CLgraph}.
If $h$ is an admissible change supported in $\overline{B_R}$ and $w$
is smooth near its support, convexity gives
\begin{equation}\label{first-energy-comparison}
 \Delta_R(w+h,w)\ge\int_{B_R}\mathcal H_s[w](x)h(x)\,dx .
\end{equation}
Indeed, first integrate the tangent inequality for $\Psi_b$ over
$|x-y|>\varepsilon$. Interchanging $x$ and $y$ combines the two linear
terms into the truncated graph operator in \eqref{op-graph}.
Subtracting the tangent plane near the support of $h$ and using the
bound on $\Psi'_b$ justifies passage to the limit.

For distinct radial pairs, let $P_\pm$ be even, $P_\pm(0)=0$, $P_\pm''=K_\pm$. Up to a common
positive constant, the height interaction for two such pairs of orbits
is
\[
             I(a,b)=P_+(a-b)+P_-(a+b).
\]
Indeed the two heights on a reflected pair of orbits are $a,-a$,
and on the other pair they are $b,-b$. Pairs on the same side give
the difference $a-b$ under $P_+$. Pairs on opposite sides give $a+b$
under $P_-$. If $ab<0$, putting $|a|,|b|$ on the positive side
places the larger height difference under $P_-$ instead of $P_+$.
This can only decrease the energy, since $P_+-P_-$ is nondecreasing
on the positive axis by \eqref{order-orbits}.
Otherwise it leaves the interaction unchanged. Thus we can replace $u_R$ by $|u_R|$ in $C$ and extend by oddness.
This change leaves the exterior datum fixed and belongs to
$W^{s,1}(\mathbb R^8)$. Indeed, $u_R$ is bounded and belongs to
$W^{s,1}(B_R)$ by  Theorem~1.3  in \cite{CLgraph}. Restricting the
bounded change to either side of the cone and extending by zero
across $\partial B_R$ add at most a bounded multiple of the
corresponding fractional perimeters in a neighborhood of the ball.
We may integrate the pointwise inequality first away from equal
radial pairs and then pass to the limit by absolute convergence of
$\Delta_R$. Uniqueness gives $u_R\ge0$ in $C$.

For $a,b\ge0$ the mixed derivative is
\[
                 I_{ab}=-K_+(a-b)+K_-(a+b)\le0 .
\]
Integrating over the rectangle between oppositely ordered pairs gives
\[
 I(a\wedge c,b\wedge d)+I(a\vee c,b\vee d)
       \le I(a,b)+I(c,d)\qquad (a,b,c,d\ge0).
\]
For heights, take the maximum and minimum in $C$ and extend them by
oddness. Integration gives
\[
 \Delta_R(u_R\wedge U,u_R)+\Delta_R(u_R\vee U,U)\le0 .
\]
Both terms are nonnegative. For the first this follows from minimality.
For the second, the change in $U$ has the same sign as $\mathcal H_s[U]$
in each chamber, so \eqref{first-energy-comparison} applies.
Uniqueness then gives $u_R\le U$ in $C$.

The same inequality for $u_R$ and $L$ reads
\[
 \Delta_R(u_R\vee L,u_R)+\Delta_R(u_R\wedge L,L)\le0 .
\]
The first term is again nonnegative by minimality. In the second
term the change in $L$ is $-w$ in $C$, where $w=(L-u_R)_+$.
First use $-(w-\delta)_+$ and extend by oddness. In
$\overline{B_R}\cap C$ its support lies where $L\ge\delta$, a
positive distance from $\partial\{L>0\}$ and the cone. There $L$ is
smooth and $\mathcal H_s[L]\le0$. Curvature and variation again have
the same sign in both chambers. By \eqref{first-energy-comparison}
the energy difference is nonnegative. The tests converge in
$W^{s,1}(\mathbb R^8)$ as $\delta\downarrow0$ by Lipschitz
truncation and dominated convergence. Thus the second term is
nonnegative as well. Uniqueness yields
\[
                         L\le u_R\le U\qquad\hbox{in } C.
\]
The changes in $L$ preserve its own exterior datum throughout.

On each fixed ball the two comparisons bound the oscillation
independently of $R$. The local gradient estimate of Cabr\'e and
Cozzi, Theorem~1.1 in \cite{CCgraph} gives compactness in the topology of
local uniform convergence. Upon taking a sequence $R_j\to\infty$,
the subgraphs converge in $L^1_{\rm loc}$ to the subgraph of a
locally Lipschitz entire function $u$. The limit locally minimizes
the $s$-perimeter by compactness of local minimizers \cite{CRS}, and its height is smooth by  Theorem~1.10 in \cite{CLgraph} and the regularity theorem of Barrios, Figalli and Valdinoci \cite{BFV}. The inequalities $L\le u\le U$ in $C$
are preserved. By \eqref{lowergrowth}, $u$ is positive somewhere in $C$. The only affine function with these symmetries is zero, so $u$ is non-affine.

Suppose now that $u(x)=0$ at some $x\in C$. In the graph formula each pair of orbits contributes a
negative multiple of $\int_0^{u(y)}(K_+(h)-K_-(h))\,dh$.
For $x,y\in C$ the kernel inequality is strict, by strict convexity
and $A>A'$ in the comparison above. The lower bound in \eqref{lowergrowth}
gives an open set with $u(y)>0$. The other pairs contribute nonpositive terms. Hence $\mathcal H_s[u](x)<0$, a contradiction. Here $u$ has an
interior minimum in $C$ and the local integral is absolutely
convergent by smoothness. Finally, for each $x\in C$ the lower bound gives $R^{-1}u(Rx)\to+\infty$. On the opposite chamber this quantity tends to $-\infty$ by oddness. Bounded convergence in every ambient ball
proves the asserted convergence of characteristic functions. This
completes the proof of Theorem~\ref{graphmain}.

\subsection*{Horizontal sections at large radius}
Fix a height $a>0$. At every sufficiently large radius $r$, the section
$\{u_s=a\}$ meets the sphere of radius $r$ in $C$. Indeed, along a
meridian the height is zero at $q=0$ and exceeds $a$ at $q=1$ by
\eqref{solutionheight}. At every such intersection,
\[
   \frac{a}{C_s r^{n_s}}\le q\le
   \frac{a+M_s}{c_s r^{n_s}} .
\]
The Euclidean distance to $\Sigma$ in the positive chamber is
$(|X|-|Y|)/\sqrt2=rq/(\sqrt{1+q}+\sqrt{1-q})$. Thus on a fixed positive horizontal section
the normal distance to the cone is bounded above and below by positive
multiples of $r^{-m_s}$.

\appendix
\section{The quartic curvature near the cone}\label{nearq}
We prove the curvature bound in Lemma~\ref{quartic-both} for
$0<q\le1/2$, where the quartic levels approach the cone.
Set $\Phi=|X|^4-|Y|^4$ and $E_t=\{\Phi<t\}$. We use $u$ for the
angular parameter $Q/r^2$ in this appendix. On the unit sphere put
\[
 p(u)=\big(\sqrt{(1+u)/2}\,e,\sqrt{(1-u)/2}\,e\big),\qquad
 K_s(u)=H_s^{(8)}[E_u](p(u)).
\]
In these coordinates the desired bound is $K_s(u)\ge |S^7|u/200$. At $u=0$ the
signed volume of every ball centered on the cone vanishes by symmetry.
We must recover a positive term of order $u$ after integration over
the radii. Balls that contain the vertex give such a term and admit an
explicit calculation in polar coordinates about the origin. For the
smaller balls we estimate how much their negative contribution can
subtract from it. The evaluation point has unit radius, so the two
integrals meet at $r=1$.
\subsection{The signed volume of a ball}
For $r>0$ and $0\le u\le1$ write
\[
 V(r,u)=\int_{B_r(p(u))}\sgn(\Phi(y)-u)\dd y .
\]
A halfspace through the center has zero signed volume
at every radius. Write $\ell(y)=\nabla\Phi(p(u))\cdot(y-p(u))$ for a
linear defining function of the tangent halfspace. For $r$ small, the
set on which $\sgn(\Phi-u)$ and $\sgn\ell$ differ has volume at most
$Cr^9$ in $B_r(p(u))$. Indeed, in coordinates over the tangent plane
the defining graph is bounded by $C|y'|^2$ in seven tangential variables.
The bounds are uniform in $u$ because $\nabla\Phi$ never vanishes on the
unit sphere. Subtract the tangent sign in the curvature integral and use
\[
              |p(u)-y|^{-8-s}=(8+s)\int_{|p(u)-y|}^\infty r^{-9-s}\dd r .
\]
Fubini's theorem then gives
\begin{equation}\label{balls}
                    K_s(u)=(8+s)\int_0^\infty V(r,u)r^{-9-s}\dd r.
\end{equation}
The absolute majorants after subtraction are $Cr^{-s}$ near $r=0$ and $Cr^{-1-s}$ for $r\ge1$. The same bounds hold at $u=1$, since $p(1)=(e,0)$ is a regular point of its level. At $u=0$ factor exchange
gives $V(r,0)=0$ for every $r$.

\subsection{Balls containing the vertex}\label{largeradii}
Let $Q(X,Y)=|X|^2-|Y|^2$, so that $\Phi(y)=|y|^2Q(y)$. In this section $0<u<1$.
\begin{lemma}\label{largelemma}
For $0<s<1$ and $0<u<1$ we have
\begin{equation}\label{outer}
 \frac{8+s}{|S^7|u}\int_1^\infty V(r,u)\frac{dr}{r^{9+s}}
 \ge \frac{63}{512}-\frac{3}{4\pi(1+u)}
 \left[u^2\left(\log 2+\tfrac14+\tfrac14\log(1/u)\right)+\frac u8\right].
\end{equation}
\end{lemma}
\begin{proof}
\emph{The integral over the cone.}
Inside $B=B_r(p(u))$ we have, up to a null set,
\[
 \sgn(\Phi-u)=\sgn Q-2\mathbf{1}_{\{0<\Phi<u\}} .
\]
We compute the first term exactly and estimate the volume of the strip
$0<\Phi<u$. This retains the positive contribution in \eqref{tangentlayer}.

The cone contribution
$C_r(u)=\int_{|y-p(u)|<r}\operatorname{sgn}Q(y)\,dy$
is a polynomial in $a=r^2-1$ for $r\ge1$. More precisely,
\begin{equation}\label{eq:ballconepoly}
 \frac{C_r(u)}{|S^7|}=
 u\left[\frac{3a^3}{16}+\frac{15a^2}{32}
          +\frac{5(21-u^2)a}{256}+\frac{7(9-u^2)}{512}\right].
\end{equation}
Indeed, for $y=R\eta$ with $\eta\in S^7$ and $h=p(u)\cdot\eta$, the
radial interval in the ball is $0<R<h+\sqrt{a+h^2}$. Pairing
$\eta$ with $-\eta$ replaces the eighth power of the upper endpoint by
\[
 a^4+32a^3h^2+160a^2h^4+256ah^6+128h^8 .
\]
Write $v=Q(\eta)$ and use its density $3(1-v^2)/4$ on $[-1,1]$
for uniform probability measure on $S^7$. Indeed, $(1+v)/2=|\eta_X|^2$ has density $6t(1-t)$ on
$(0,1)$ by polar coordinates in the two four-dimensional factors. Conditionally on $v$,
\[
 h=\tfrac12\sqrt{(1+u)(1+v)}\,\xi_1+
    \tfrac12\sqrt{(1-u)(1-v)}\,\zeta_1
\]
with $\xi,\zeta$ independent and uniform on $S^3$. Let $c,d$ denote the two coefficients. The vector $c\xi+d\zeta$ is
rotationally invariant, so its first coordinate $h$ has the law of
$LZ$, where $L=|c\xi+d\zeta|$ and $Z$ is an independent first
coordinate of a uniform point on $S^3$.
If $W=\xi\cdot\zeta$, then
\[
 L^2=S+B W,\qquad S=c^2+d^2=\frac{1+uv}{2},\qquad
 B=2cd=\frac{\sqrt{(1-u^2)(1-v^2)}}2 .
\]
Both $W$ and $Z$ have density $f(z)=\tfrac2\pi\sqrt{1-z^2}$ on $(-1,1)$,
extended by zero elsewhere. Their odd moments vanish, and
$\gamma_j=\E Z^{2j}=(2j)!/(4^j j!(j+1)!)$. Expanding the powers of $L^2$ gives the four moments
\[
\begin{array}{c|c|l}
 j&\gamma_j&\E(h^{2j}\mid v)/\gamma_j\\ \hline
 1&1/4&S\\
 2&1/8&S^2+B^2/4\\
 3&5/64&S^3+3SB^2/4\\
 4&7/128&S^4+3S^2B^2/2+B^4/8
\end{array}
\]
Only the odd powers
of $v$ in the last column contribute after multiplication by $\sgn v$. The required integrals are
\[
  \E[(\sgn v)v^{2k+1}]=\frac32\int_0^1 v^{2k+1}(1-v^2)\dd v
                         =\frac{3}{4(k+1)(k+2)}.
\]
Thus the signed moments $\E[(\sgn v)h^{2j}]$ for $j=1,2,3,4$ are, in order,
\[
 \frac{3u}{64},\qquad\frac{3u}{128},\qquad
 \frac{5u(21-u^2)}{8192},\qquad \frac{7u(9-u^2)}{8192}.
\]
Multiplication by the coefficients of the radial polynomial and the factor
$1/8$ from $\int R^7\dd R$ gives \eqref{eq:ballconepoly}.

\emph{The volume between two levels.}

Let $r>1$, set $a=r^2-1$ and let $d\mu_\lambda=d\mathcal H^7/|\nabla\Phi|$ on the regular part of $\Phi=\lambda$. Then
\[
 V(r,u)=C_r(u)-2\int_0^u \mu_\lambda(B_r(p(u)))\,d\lambda .
\]
For
$y=R\eta$ conditional on $Q(\eta)=v$, let $P_v(k)$ be the probability that
$p(u)\cdot\eta>k$. Here $k=(R^2-a)/(2R)$ expresses the ball condition. Since $\Phi=R^4v$,
the polar element $R^7\dd R\dd v$ becomes $R^3\dd R\dd\lambda$. The
bounds $v\le1$ and $|y|\le r+1$ give
\[
 \mu_\lambda(B_r(p(u)))=\tfrac34|S^7|\!
 \int_{\lambda^{1/4}}^{r+1}R^3(1-v^2)P_v(k)\,dR,
 \qquad v=\lambda/R^4 .
\]
At $\lambda=0$ one can integrate first in $R$. With
$h=p(u)\cdot\eta$ conditional on $v=0$,
$\E h^2=1/8$ and $\E h^4=(5-u^2)/128$. Pairing the two signs of $h$
in $(h+\sqrt{a+h^2})^4$ gives
\[
 \frac{\mu_0(B_r(p(u)))}{|S^7|}=\frac{3}{16}
           \left[a^2+a+\frac{5-u^2}{16}\right].
\]
Consequently,
\begin{equation}\label{tangentlayer}
 \frac{C_r(u)-2u\mu_0(B_r(p(u)))}{|S^7|u}
 =\frac{3a^3}{16}+\frac{3a^2}{32}
       +\frac{(9-5u^2)a}{256}+\frac{3+5u^2}{512}
 =:P_u(a).
\end{equation}

We now estimate the error in replacing the volume of the strip by
$u\mu_0(B_r(p(u)))$. We keep $p(u)$ and $r$ fixed and vary $v=\lambda/R^4$. Recall the coefficients
$c=\sqrt{(1+u)(1+v)}/2$, $d=\sqrt{(1-u)(1-v)}/2$. The representation
$h=LZ$ above gives
\[
       P_v(k)=\E\int_{k/L}^{\infty} f(z)\dd z,\qquad
       L^2=c^2+d^2+2cdW .
\]

For fixed $W$, differentiation of $L^2$ gives
\[
 (1-v^2)\partial_v\log L=\frac{u+v}{4L^2}-\frac v2 .
\]
We also have $\E L^{-2}=c^{-2}$ since $c\ge d$. Indeed
$|x|^{-2}$ is harmonic in $\mathbb R^4\setminus\{0\}$, so its
spherical average over $c\xi+dS^3$ equals $c^{-2}$ for $d<c$.
The limiting equality at $c=d$ also follows by integrating
$(2c^2(1+W))^{-1}$ against $f$.

Set $G_v(k)=(1-v^2)P_v(k)$. With $z=k/L$ one has
\[
 \partial_vG_v(k)=-2vP_v(k)+\E\left[zf(z)
                    \left(\frac{u+v}{4L^2}-\frac v2\right)\right].
\]
For $k\ge0$, using $0\le zf(z)\le1/\pi$ for $z\ge0$ gives
\[
 \partial_v G_v(k)\le \frac{u+v}{4\pi}\E L^{-2}
 \le\frac{u+v}{\pi(1+u)} .
\]
For $k<0$, $P_v(k)\ge1/2$ and $-1/\pi\le(k/L)f(k/L)\le0$, so
$\partial_v G_v(k)\le-v+v/(2\pi)\le0$. The derivative argument
applies for every $0<u<1$, $0\le v<1$, since $c>d$, and extends
to the integrated inequality at $v=1$ by continuity.

For $R<\lambda^{1/4}$ the level $\Phi=\lambda$
is absent, so dropping this part of the $\mu_0$ integral gives an upper bound for the difference.
For $R\ge\lambda^{1/4}$ we integrate the upper bound for $\partial_vG_v(k)$ from zero to $\lambda/R^4$. For either sign of $k$ this gives
\begin{align*}
 \frac{\mu_\lambda(B_r(p(u)))-\mu_0(B_r(p(u)))}{|S^7|}
 &\le\frac{3}{4\pi(1+u)}\int_{\lambda^{1/4}}^{r+1}
        \left(\frac{u\lambda}{R}+\frac{\lambda^2}{2R^5}\right)dR\\
 &\le\frac{3}{4\pi(1+u)}\left(
 u\lambda\log\frac{r+1}{\lambda^{1/4}}+\frac{\lambda}{8}\right).
\end{align*}
Integrating in $\lambda$ and using \eqref{tangentlayer} gives
\[
 \frac{V(r,u)}{|S^7|u}\ge P_u(r^2-1)-
 \frac{3}{4\pi(1+u)}
 \left[u^2\left(\log(r+1)+\tfrac14\log(1/u)+\tfrac18\right)
       +\frac{u}{8}\right].
\]
On $[1,\infty)$ the measure $(8+s)r^{-9-s}dr$ has total mass one
and tail $r^{-8-s}$. Since every coefficient of $P_u$ is positive,
the expectation of $P_u(r^2-1)$ is smallest at $s=1$ on $0<s\le1$.
The moments there are
\[
 9\int_1^\infty (r^2-1)^j r^{-10}\,dr
 =\frac{\Gamma(j+1)\Gamma(9/2-j)}{\Gamma(9/2)},\qquad 0\le j\le3.
\]
For $j=0,1,2,3$ these moments are $1,2/7,8/35,16/35$, respectively.
Substitution in \eqref{tangentlayer} gives $63/512+15u^2/3584$. Also
$\log(r+1)\le\log2+\log r$ and the expectation of $\log r$ is
$1/(8+s)\le1/8$. Together these inequalities give \eqref{outer}.
\end{proof}

For $r\ge2$, \eqref{eq:ballconepoly} bounds the cone contribution
in absolute value by $Cu r^6$. The polar formula for $\mu_\lambda$ and
$P_v(k)\le1$ give $\mu_\lambda(B_r(p(u)))\le C(r+1)^4$ for $0\le\lambda\le u$.
Hence $|V(r,u)|\le Cu r^6$. In particular
the absolute value of its weighted integral from $r=A$ to infinity is bounded
by $CuA^{-2-s}$ for $A\ge2$, uniformly for $0<s<1$. The factor $r^{-2}$ in this bound comes from subtracting the volumes before integrating in $r$.

\subsection{Balls of radius less than one}\label{smallradii}
For $r<1$ we estimate the negative part of $V(r,u)$.
\begin{lemma}\label{smalllemma}
There is a constant $K<0.005425$, independent of $s$ and $u$, such that for $0<u<1$
\begin{equation}\label{innerdebt}
 \frac{1}{u|S^7|}\int_0^1[V(r,u)]_-\frac{dr}{r^{10}}
 \le \frac{K}{\sqrt{1-u^2}},
 \qquad [w]_-:=\max(0,-w).
\end{equation}
\end{lemma}
\begin{proof}
Put $\alpha=\sqrt{(1+u)/2}$, $\beta=\sqrt{(1-u)/2}$, and introduce
the orthogonal coordinates $X=\alpha W+\beta Z$, $Y=\beta W-\alpha Z$.
Then $p(u)$ corresponds to $(e,0)$ and
\[
 Q=u(|W|^2-|Z|^2)+2\sqrt{1-u^2}\,W\cdot Z .
\]
Write $w=|W|$, $z_0=|Z|$, $\kappa=u/\sqrt{1-u^2}$, and put
\[
 A(w,z_0)=\frac{w^2-z_0^2-(w^2+z_0^2)^{-1}}{2w z_0}.
\]
Integration in the direction of $Z$ with uniform probability on $S^3$
replaces $\sgn(\Phi-u)$ by $g(\kappa A)$, where $g$ is odd,
$g(t)=(4/\pi)\int_0^{\min(1,t)}\sqrt{1-y^2}\,dy$ for $t\ge0$.
Thus $g$ is nondecreasing and concave on the positive axis and has
Lipschitz constant $4/\pi$.

Set $w=1+rx$, $z_0=rh$. The radial integration is over the half
disk $h\ge0$, $x^2+h^2\le1$. For fixed $w,z_0$, the fraction of
directions of $W$ for which $|W-e|^2+z_0^2<r^2$ is
\[
 \frac{2r^3}{3\pi w^{3/2}}(1-x^2-h^2)^{3/2}J(m),\quad
 m=\frac{r^2(1-x^2-h^2)}{2w},\quad
 J(m)=\frac32\int_0^1 y^{1/2}(1-my/2)^{1/2}\,dy .
\]
The first coordinate of $\widehat W$ has density $(2/\pi)\sqrt{1-t^2}$
and must exceed $1-m$. Substitution of $t=1-my$ gives the formula.
Since $r^2(1-x^2-h^2)\le1-r^2x^2\le2(1+rx)$, we have $0\le m\le1$.
On this interval $J$ is positive, nonincreasing and at most one.
Multiplication by the radial factor $w^3$ leaves the weight $w^{3/2}$.

For $x\ge0$ put $w_\pm=1\pm rx$, $A_\pm=A(w_\pm,rh)$,
$M_\pm=w_\pm^{3/2}$, and let $J_\pm$ denote the corresponding values
of $J$. Since $w_-\le1$, we have $(w_-^2-z_0^2)(w_-^2+z_0^2)=w_-^4-z_0^4\le1$ and hence $A_-\le0$.
Also $M_+\ge M_-$. The two cap parameters satisfy $m_+\le m_-$, giving $J_+\ge J_-$. We claim
\begin{equation}\label{gpair}
 M_+J_+g(\kappa A_+)+M_-J_-g(\kappa A_-)
 \ \ge\ -\frac{4\kappa}{\pi}[M_+ A_++M_- A_-]_- .
\end{equation}
In polar coordinates in $W,Z$ the paired expression gives
\begin{align*}
 \frac{V(r,u)}{|S^7|r^8}
   =\frac8\pi\int_{\substack{x,h>0\\ x^2+h^2<1}}
      &h^3(1-x^2-h^2)^{3/2}\\[-2mm]
      &{}\cdot\big[M_+J_+g(\kappa A_+)+M_-J_-g(\kappa A_-)\big]\dd x\dd h .
\end{align*}
Here the factor $8/\pi$ includes $|S^3|^2/|S^7|=12$ and the factor
$2/(3\pi)$ from the cap formula. To prove \eqref{gpair} consider three cases.
If $A_+\le0$, the claim follows from the Lipschitz bound and $J_\pm\le1$.
If $A_+\ge |A_-|$ the left side is nonnegative. In the remaining case,
concavity gives $g(\kappa A_+)\ge (A_+/|A_-|)g(\kappa |A_-|)$.
Multiplying by $M_+J_+$ and using $J_+\ge J_-$ bounds the pair below by
$(M_+A_++M_-A_-)J_-g(\kappa |A_-|)/|A_-|$. Now use
$J_-g(\kappa|A_-|)/|A_-|\le4\kappa/\pi$.

Take $x=lc$, $h=l\sqrt{1-c^2}$ on the positive quadrant, with
$0<l,c<1$. Write $a=rl$, $z=a^2$, $b=c^2$ and set
\[
 v=\frac{b}{1+\sqrt{1-zb}},\quad
 D=(1-z)^2+4z(1-b),\quad
 L=1+2v^2+(2v+2b-1)(2-4b+z).
\]
The cancellation at $a=0$ in the paired linear expression is given by
\begin{equation}\label{pairfactor}
 2a\sqrt{1-b}\,(M_+ A_++M_- A_-)
 = (\sqrt{1+ac}+\sqrt{1-ac})\frac{z^2L}{D}.
\end{equation}
For fixed $0<c<1$, the two terms $A_\pm$ tend to
$\pm2c/\sqrt{1-c^2}$ as $a\to0$, but their weighted sum is
$O(a^3)$ by \eqref{pairfactor}. We use this cancellation in the
integral in $r$.

For a verification of \eqref{pairfactor}, write $S_\pm=\sqrt{1\pm ac}$.
Since $w_\pm^2+z_0^2=1+z\pm2ac$ and
$w_\pm^2-z_0^2=1\pm2ac+z(2b-1)$, its left side equals
\[
 \sum_\pm S_\pm\left[1\pm2ac+z(2b-1)
                         -\frac1{1+z\pm2ac}\right].
\]
The product of the two denominators is $D$. Also
$ac(S_+-S_-)/(S_++S_-)=zv=1-\sqrt{1-zb}$. Thus division by $S_++S_-$ gives
\[
             1+2zv+2zb-z-\frac{1+z-2zv}{D}.
\]
Now use $D=1+(2-4b)z+z^2$ and $2v-b=zv^2$. After multiplication by $D$
the constant and the first-order terms cancel,
giving $z^2[1+2v^2+(2v+2b-1)(2-4b+z)]$, as asserted.

Since $h^3\,dx\,dh=l^4(1-c^2)\,dl\,dc$,
\eqref{gpair} implies
\[
 \frac{[V(r,u)]_-}{u|S^7|r^8}
 \le\frac{32}{\pi^2\sqrt{1-u^2}}
 \int_0^1 l^4(1-l^2)^{3/2}\int_0^1
 (1-c^2)[M_+ A_++M_- A_-]_-\,dc\,dl .
\]
For $r\le 1/2$, $D\ge(1-r^2)^2$ and $L$ in \eqref{pairfactor} is
bounded. The factor $1/\sqrt{1-c^2}$ from solving \eqref{pairfactor}
for the paired sum is integrable against $(1-c^2)\dd c$. This gives $[V(r,u)]_-\le C u r^{11}/\sqrt{1-u^2}$ for these radii. To obtain the constant on $0<r<1$, integrate the preceding double integral in $\dd r/r^2$. At fixed $l$,
$a=rl$ gives $\dd r/r^2=l\,\dd a/a^2$, with $0<a<l<1$. Interchanging
$a,l$ leaves the factor $a^{-2}$ and yields the integral
\[
 \int_a^1 l^5(1-l^2)^{3/2}\,dl=(1-z)^{5/2}H(1-z),\qquad
 H(y)=\tfrac15-\tfrac27 y+\tfrac19 y^2.
\]
Inserting \eqref{pairfactor}, bounding the sum of square roots by two
and using $a\,da=dz/2$, we obtain
\begin{equation}\label{debtcubature}
 \frac{1}{u|S^7|}\int_0^1[V(r,u)]_-\frac{dr}{r^{10}}
 \le\frac{16}{\pi^2\sqrt{1-u^2}}
 \int_0^1\!\int_0^1
      \frac{(1-z)^{5/2}H(1-z)}{D}
        \sqrt{1-b}\,[L]_-\,dc\,dz .
\end{equation}
The bound at the corner $(z,c)=(1,1)$ follows from
$(1-z)^{5/2}/D\le\sqrt{1-z}$. Tonelli's theorem applies to the nonnegative majorants.
Take $K$ to be $16/\pi^2$ times the double integral in \eqref{debtcubature}. The upper bound in Lemma~\ref{rational} proves \eqref{innerdebt}.
\end{proof}

\subsection{The resulting pointwise bound}\label{integration}
Lemma~\ref{smalllemma} and $s<1$ give
\[
 \frac{8+s}{|S^7|u}\int_0^1 V(r,u) r^{-9-s}\,dr
      \ge -\frac{9\cdot0.005425}{\sqrt{1-u^2}}.
\]
In Lemma~\ref{largelemma} use
$u\log(1/u)\le1-u$. As $63/512>0.12$,
$3\log 2/(4\pi)<0.166$ and $9/(32\pi)<0.09$, adding the two estimates
in \eqref{balls} gives
\begin{equation}\label{fu}
 \frac{K_s(u)}{|S^7|u}\ge f(u),\qquad
 f(u)=0.12-\frac{0.166u^2+0.09u}{1+u}-\frac{0.049}{\sqrt{1-u^2}} .
\end{equation}
The right-hand side is decreasing in $u$ and at $u=1/2$ equals
$187/3000-49/(500\sqrt3)>1/200$. This proves the asserted bound.
\subsection{An exact upper bound for the small-radius integral}\label{appendix}
We bound the double integral in \eqref{debtcubature} by a rational upper sum.
\begin{lemma}\label{rational}
Let $b=c^2$, and let $D,L,H$ be as in Section~\ref{smallradii}. Then
\[
 K=\frac{16}{\pi^2}\int_0^1\!\int_0^1
 \frac{(1-z)^{5/2}H(1-z)}{D}\sqrt{1-b}\,[L]_-\,dc\,dz
 \ <\ 0.005425.
\]
\end{lemma}
\begin{proof}
Divide each coordinate $z,c$ into 128 equal
intervals. Write $[z_0,z_1]$ for an interval in the first coordinate and $[b_0,b_1]$
for the range of $b=c^2$ on an interval in the second coordinate. Bound all nonnegative square
roots below by $2^{-16}\lfloor 2^{16}\sqrt{x}\rfloor$ and above by this
quantity plus $2^{-16}$. Denote these two rounding operations by
$\ell(x)$ and $\ell^+(x)$. They are computed without
floating point arithmetic. For $x=p/d\ge0$ rational,
$2^{16}\ell(x)$ is the integer square root of
$\lfloor 2^{32}p/d\rfloor$. The function
$v=b/(1+\sqrt{1-zb})$ is nondecreasing in both $z$ and $b$. Hence we may take
\[
 v_0=\frac{b_0}{1+\ell^+(1-z_0b_0)},\qquad
 v_1=\frac{b_1}{1+\ell(1-z_1b_1)} .
\]
Put $I=[2v_0+2b_0-1,2v_1+2b_1-1]$ and
$J=[2-4b_1+z_0,2-4b_0+z_1]$. Then $L$ is bounded below by
$1+2v_0^2+\min_{i\in I,\,j\in J}ij$, where the minimum is attained at endpoints.
Writing $J_0(z)=(1-z)^{5/2}H(1-z)$, bound $J_0(z)/D$ above by the smaller of
\[
 \frac{J_0(z_0)}{(1-z_1)^2+4z_0(1-b_1)},\qquad
 \sqrt{1-z_0}\,H(1-z_1).
\]
Use only the second bound if the first denominator vanishes. Indeed $H'(y)=-2/7+2y/9<0$ on $[0,1]$, and
$J_0(z)=\int_{\sqrt z}^1 l^5(1-l^2)^{3/2}\dd l$ decreases as well.
The second bound follows directly from $D\ge(1-z)^2$. Use $\sqrt{1-b_0}$ for the remaining square root.
Round each resulting nonnegative product up to a multiple of $2^{-32}$.
Let $S$ be the sum of their integer numerators. Since $\pi>3.14$, the
upper sum including the prefactor is at most
\[
  \frac{16}{(3.14)^2}\,\frac{S}{128^2\,2^{32}}<0.005425 .
\]
The supplementary program \texttt{check\_quartic\_inner.py} computes
$S$ and checks the last inequality by integer arithmetic. The partial
sums and the exact rational bound are recorded with the program.
\end{proof}

\section{The quartic curvature up to the axis}\label{farq}
We complete the proof of Lemma~\ref{quartic-both} by estimating the
quartic curvature on the remaining interval $1/2\le q\le1$, including
the axis $Y=0$.
Let $1/2\le\tau\le1$ and take
$p_\tau=(\sqrt{1+\tau}\,e,\sqrt{1-\tau}\,e)$. Since $p_\tau/\sqrt{2}$ has unit radius and the curvature has degree
$-s$, we have
$K_s(\tau)=2^{s/2}H_s^{(8)}[E_{4\tau}](p_\tau)$.
We write the fractional kernel as a positive superposition of Gaussian
kernels. Under each Gaussian measure the two four-dimensional factors
are independent. Thus the signed mass of a quartic level can be found
by comparing two independent squared radii. We prove a strict sign for
each Gaussian width and a uniform positive lower bound on one interval
of widths. That interval supplies the lower bound for the curvature.
\subsection*{The Gaussian integral}
Put $b=s/2$ and, for $\rho>0$, let
\[
 A=\rho(1+\tau),\quad B=\rho(1-\tau),\quad
 \alpha=B/A,\quad D=A^2-B^2.
\]
Let $Z,W$ be independent Gaussian vectors with density $\pi^{-2}e^{-|z|^2}$ in $\R^4$.
Write $U=|\sqrt A\,e_1+Z|^2$, $V=|\sqrt B\,e_1+W|^2$, and set
\[
 p(\rho,\tau)=\PP\{U>\sqrt{V^2+D}\},\qquad
 J_b(\tau)=\int_0^\infty \rho^{b-1}\big(p(\rho,\tau)-1/2\big)\dd\rho.
\]
The Laplace formula for $|z|^{-8-s}$ gives $H_s[E_{4\tau}](p_\tau)=
2\pi^4 J_b(\tau)/\Gamma(4+b)$, as in Lemma~3.3 \cite{NP}.
Subtracting the tangent halfspace before using Fubini gives absolute integrability near the evaluation point.

\subsection*{Broad Gaussian kernels}
Let $f_A$ denote the density of $U$ and $g_A$ the noncentral gamma density with
the same noncentrality $A$, shape three and rate one. With
\[
 F(z)=\sum_{j=0}^\infty\frac{z^j}{j!(j+1)!},
 \qquad f_A(x)=xe^{-A-x}F(Ax),
\]
one has $\partial_A f_A=g_A-f_A=-\partial_xg_A$ by differentiation of the series.
With $p_0=\PP(U>V)$ and $c=\sqrt{AB}$ we have
\begin{align*}
 \int_0^\infty f_A(y)f_B(y)\frac{\dd y}{y}
 &=\frac{e^{-\rho}}{2c}I_1(c),\\
 \rho^{-1}\partial_\tau p_0
 &=\frac{e^{-\rho}}4
 \left(I_0(c)+(1+2\rho)\frac{I_1(c)}c+\rho^2\frac{I_2(c)}{c^2}\right).
\end{align*}
Here $I_j$ denotes the modified Bessel function and values at $c=0$ are obtained by continuity.
Indeed, integration of the Bessel series gives
\[
 \int_0^\infty e^{-ty} I_1(2\sqrt{Ay}) I_1(2\sqrt{By})\dd y
 =t^{-1} e^{(A+B)/t} I_1(2c/t),\qquad t>0.
\]
Setting $t=2$ gives the first identity. Differentiating first in $t$ gives
$M=\int f_Af_B=e^{-\rho}(I_0(c)+\rho I_1(c)/c)/4$.
Differentiation of $p_0$ and integration by parts show that
$\rho^{-1}\partial_\tau p_0=\int(f_Ag_B+f_Bg_A)=(\partial_A+\partial_B+2)M$.
This proves the second identity.

Assume $0<\rho\le1$. Since $p_0(\rho,0)=1/2$, positivity of the Bessel series yields
$p_0-1/2\ge\tau\rho e^{-\rho}(3/8+\rho/4)$.
Also $F'\le F/2$ term by term and $A\le2$. It follows that $f_A(y)/y$ is nonincreasing. Hence
\[
 p_0-p(\rho,\tau)
 \le\frac D2\int_0^\infty f_A(y)f_B(y)\frac{\dd y}{y}
 =\tau\rho^2 e^{-\rho}\frac{I_1(c)}c.
\]
For $0\le c\le1$ the series for $I_1(c)/c$ starts at $1/2$ and each subsequent term is at most $1/8$ of the preceding one. Thus
\begin{equation}\label{small}
 p(\rho,\tau)-1/2\ge\tau\rho e^{-\rho}(3/8-9\rho/28)>0
 \qquad(0<\rho\le1,\ 0<\tau\le1).
\end{equation}

\subsection*{Gaussian parameters between one and five}
For $1\le\rho\le5$ we prove
\begin{equation}\label{directprob}
 \inf_{1\le\rho\le5,\ 1/2\le\tau\le1}p(\rho,\tau)
 >\frac{13}{25}.
\end{equation}
A noncentral gamma
variable with shape two and noncentrality $a$ has, conditional on
$J\sim\operatorname{Poisson}(a)$, the gamma law with integer shape
$J+2$ and rate one. This gives stochastic monotonicity in $a$ by
coupling the Poisson indices and summing independent exponentials.
Partition the rectangle into $64\times32$ cells, with respective
side lengths $1/16$ and $1/64$. On a cell $[r,R]\times[t,T]$ use
$A_0=r(1+t)$, $B_1=R(1-t)$ and $D_1=4R^2T$. These changes decrease
the probability $\PP(U>\sqrt{V^2+D})$.

Write $P_k(a)=e^{-a}a^k/k!$. For $0\le y\le16$ take consecutive
intervals $[y_i,y_{i+1}]$ of length $1/128$. Let $x_i$ be
$\sqrt{y_{i+1}^2+D_1}$ rounded up to a multiple of $1/1024$.
Since the gamma survival at $x$ for shape $j+2$ is
$\sum_{m=0}^{j+1}P_m(x)$, a lower sum for the probability on the cell is
\[
 \frac1{128}\sum_{i=0}^{2047}
 \left(\sum_{k=0}^{32}P_k(B_1)\,
       e^{-y_{i+1}}\frac{y_i^{k+1}}{(k+1)!}\right)
 \left(\sum_{j=0}^{32}P_j(A_0)\sum_{m=0}^{j+1}P_m(x_i)\right).
\]
All omitted contributions are nonnegative. The program
\texttt{check\_quartic\_positive.cpp} evaluates these sums with
nonnegative integers in units of $2^{-48}$. For $e^{-x}$ it starts
with $1-x/2^{20}$ rounded down and squares twenty times, rounding
down at each step. The bound follows from $(1-x/2^{20})^{2^{20}}\le e^{-x}$.
The square root for $x_i$ is verified by integer square comparisons.
The smallest numerator over all $2048$ cells occurs at $r=79/16$, $t=1/2$, and gives \eqref{directprob}.
\subsection*{Narrow Gaussian kernels}
Let $N=Z_1$, $M=W_1$, $S=|Z|^2-N^2$ and $T=|W|^2-M^2$.
These four variables are independent, and $S,T$ have gamma law of shape $3/2$ and rate one.
With $v=V-B=2\sqrt B M+M^2+T$ we have $\E v^2=2B+6$. Define $R(v)$ by
\[
 \sqrt{A^2+2Bv+v^2}=A+\alpha v+R(v),\qquad
 R(v)=\frac{(1-\alpha^2)v^2}{\sqrt{A^2+2Bv+v^2}+A+\alpha v}.
\]
For $0\le\alpha\le1/2$, we compare the events
$2\sqrt A N>2\alpha\sqrt B M-S$ and
$2\sqrt A N>2\alpha\sqrt B M-S+\alpha(M^2+T)+R(v)$
using the conditional density bound $1/(2\sqrt{\pi A})$ for $2\sqrt A N$ given $M,S,T$.
The latter event implies the one defining $p$, since $N^2\ge0$. Setting
$L=A(1+\alpha^3)$ we get
\begin{align}
 p-1/2
 &\ge\frac{1}{2\sqrt{\pi L}}\E\int_0^S e^{-u^2/(4L)}\dd u
       -\frac{2\alpha+\E R(v)}{2\sqrt{\pi A}} \notag\\
 &\ge\frac1{2\sqrt{\pi A}}
 \left[\frac{3/2-35/(32 L)}{\sqrt{1+\alpha^3}}
             -2\alpha-\E R(v)\right].\label{basic}
\end{align}
In the last inequality we used $e^{-x}\ge1-x$, $\E S=3/2$ and $\E S^3=105/8$.

For $\tau\ge1/2$ we have $\alpha\le1/3$.
Put $k=\sqrt{1-\alpha^2}$ and $c_0=k/(1+k)$. For all $v\ge-B$ the
denominator in $R$ is at least $Ak(1+k)$, and for $v\ge0$ it is at least $2A$.
Writing $v_-=\max(-v,0)$, we have $v_-\le2\sqrt B\max(-M,0)$ and $\E v_-^2\le B$. Thus
\[
 2\alpha+\E R(v)\le \alpha(2+c_0+k^2/2)+3k^2/A .
\]
The right-hand side is largest at $\alpha=1/3$, $A=15/2$ on
$0\le\alpha\le1/3$, $A\ge15/2$. Indeed $\alpha k/(1+k)$ is increasing there,
as direct differentiation shows, and $2\alpha+\alpha(1-\alpha^2)/2+
3(1-\alpha^2)/A$ has positive derivative in $\alpha$.
The positive term in the brackets in \eqref{basic} increases with $A$ and
decreases with $1+\alpha^3$ on this range. Its minimum is
$(87/64)\sqrt{27/28}$. Using $\sqrt{27/28}>53/54$ and $c_0|_{\alpha=1/3}<17/35$,
the brackets are bounded below by
\[
 \frac{87}{64}\frac{53}{54}-\frac13(2+17/35+4/9)-16/45
 >0 .
\]
Since $A=2\rho/(1+\alpha)\ge15/2$ for $\rho\ge5$, this proves $p(\rho,\tau)>1/2$.
Together with \eqref{small} and \eqref{directprob}, this gives $p(\rho,\tau)>1/2$ for every $\rho>0$. The contribution of $1\le\rho\le5$ to $J_b(\tau)$ then gives the bound in Lemma~\ref{quartic-both}.

\section*{Acknowledgments}
M. del Pino is supported by the Royal Society Research Professorship grant
RP-R1-180114 and by the ERC/UKRI Horizon Europe grant ASYMEVOL,
EP/Z000394/1. J. Wei is partially supported by the Research Grants
Council of Hong Kong through the GRF project ``On critical and
supercritical Fujita equation''.

This project grew out of a line of research that began in 2013 and draws on ideas developed in several earlier papers. In \cite{DPWnear}, we constructed a fractional Bombieri--De Giorgi--Giusti graph for \(s\) sufficiently close to \(1\). Here we construct such a graph for every \(0<s<1\).

In preparing this paper, we used ChatGPT (OpenAI) to explore parts of the mathematical argument and to revise the exposition. We independently verified all proofs and take full responsibility for the content of the paper.

\end{document}